\documentclass[10pt,a4paper]{article}

\usepackage[a4paper, margin=1in]{geometry}
\usepackage{mathtools, amssymb, amsthm}
\usepackage{bm}
\usepackage{booktabs}
\usepackage{multirow} 
\usepackage{graphicx}
\usepackage{xcolor}
\usepackage{setspace}
\usepackage{microtype}
\usepackage{caption}
\usepackage{subcaption}
\usepackage{enumitem}
\usepackage{comment} % for comment
\usepackage[table]{xcolor} %for table cell shedding

\usepackage{textgreek} %for different lambda style

\usepackage{authblk}  % author affiliation
\usepackage[
    backend=biber,
    style=authoryear-comp,
    dashed=false,
    maxcitenames=2,
    mincitenames=1,
    uniquelist=false,
    uniquename=false,
    natbib=true,
    sorting=nyt
]{biblatex}

\DeclareNameAlias{sortname}{given-family} %Name order in ref list
\renewbibmacro{in:}{%
  \ifentrytype{article}{}{\printtext{\bibstring{in}\intitlepunct}}}
\usepackage[
    colorlinks=true,
    linkcolor=black,
    citecolor=black,
    urlcolor=black
]{hyperref}
\AtEveryCite{\color{black}}

\usepackage{cleveref}
\crefname{equation}{Eq.}{Eqs.}
\Crefname{equation}{Equation}{Equations}

\newtheorem{proposition}{Proposition}

\newcommand{\R}{\mathbb{R}}
\newcommand{\Rp}{\mathbb{R}_{>0}}
\newcommand{\E}{\mathbb{E}}
\newcommand{\cA}{\mathcal{A}}

\newcommand{\Vt}{V_t}
\newcommand{\Vx}{V_x}
\newcommand{\Vxx}{V_{xx}}
\newcommand{\Vv}{V_v}
\newcommand{\Vvv}{V_{vv}}
\newcommand{\Vxv}{V_{xv}}
 
\newcommand{\gv}{g_v}
\newcommand{\gvv}{g_{vv}}
\newcommand{\gtt}{g_t}
 
\newcommand{\pistar}{\pi^{*}}
\newcommand{\cstar}{c^{*}}
\newcommand{\ustar}{u^{*}}

\title{%
  {\textbf{Merton's consumption--investment problem under Heston stochastic volatility: a physics--informed neural solution}}%
}

\author[$\dagger$]{Mominul Rubel}
\author[$\ddagger$]{Adam Meyers}
\author[$\dagger$]{Gabriel Nicolosi\thanks{Corresponding author. Email: gabrielnicolosi@mst.edu}}

\affil[$\dagger$]{Department of Engineering Management and Systems Engineering, Missouri University of Science and Technology, Rolla, MO, USA}
\affil[$\ddagger$]{Department of Industrial and Systems Engineering, University of Miami, Coral Gables, FL, USA}

\date{}

\begin{document}
% ════════════════════════════════════════════════════════════════

\maketitle
\begin{abstract}
Merton's optimal consumption-investment problem under Heston stochastic volatility admits no known closed-form solution when the risk premium is held constant and intermediate consumption is considered. Using Bellman's principle of optimality, we reformulate the problem as a Hamilton--Jacobi--Bellman (HJB) equation with a terminal condition. We then approximate its solution with neural networks (NNs), trained in a physics-informed manner to satisfy the HJB equation and its terminal condition. Unlike existing neural HJB solvers, our method requires neither trajectory-based sampling nor artificial boundary conditions on the truncated domain. We instead use the distributional properties of the variance process to restrict it to a bounded region where the lack of a boundary condition has negligible effect on the solution. The resulting solution is valid across a range of initial volatility states rather than at a single fixed state. Alongside a standard multilayer perceptron, we employ the Fourier Learning Machine, an NN architecture that represents a non-harmonic Fourier series with learnable frequencies. On the two special cases that have exact solutions, both architectures approximate the ground truth accurately. On the general problem the NN approximation and Monte Carlo-simulated results agree very closely, indicating a self-consistent solution. Our approximated solution suggests that volatility strongly affects the risk-taking but weakly affects the consumption rate, for both a risk-tolerant and a risk-averse investor.
\end{abstract}

\vspace{6pt}

% ═════════════════════════════════════════════════════════════
\section{Introduction}
\label{sec:Introduction}
% ═════════════════════════════════════════════════════════════

\noindent The optimal portfolio selection problem proposed by Robert C. Merton \citep{M1969, M1971} is a pioneering contribution in continuous-time finance, with wide applications in areas such as portfolio strategy \citep{WQW2026}, pension fund management \citep{MG2025}, life-cycle wealth planning \citep{RC2026}, and insurance \citep{S2021}. This problem is formulated as a stochastic optimal control problem (OCP), in which an investor continuously allocates wealth between risky and risk-free assets and decides how much to consume over time to maximize their overall satisfaction from (intermediate) consumption and terminal wealth. Even after more than five decades since its introduction, this problem remains of interest to researchers and practitioners, with recent studies extending Merton's work to rough \citep{HW2021} and non-Markovian volatility environments \citep{G2026}, and non-constant time discount rates \citep{MP2025}. Some methodological variations include, for instance, portfolio constraints solved via reinforcement learning \citep{CNN2025}, and policy optimization methods via Pontryagin's Minimum Principle (PMP) \citep{HJ2025}. 

Merton's problem considers a portfolio with a risk-free asset with constant rate of return $r > 0$ and a risky asset whose price process $(S_t)_{t \geq 0}$ follows a geometric Brownian motion with constant volatility. The dynamics of $S_t$ is given by the stochastic differential equation (SDE)
\begin{equation}
    \frac{dS_t}{S_t} = \mu \, dt + \xi \, dW_t^S, \label{eq:mertons_dynamic}
\end{equation}
where the drift $\mu$ is the instantaneous expected return on the risky asset, $\xi$ is the constant volatility parameter, and $W_t^S$ is a standard Brownian motion, with the superscript $S$ indicating that it relates to the stock price. Even though the constant volatility is the assumption that keeps Merton's problem analytically tractable, it fails to capture some realistic market phenomena, such as volatility clustering \citep{M1963} (large price changes tend to follow other large price changes for a given asset) and volatility smile \citep{R1994} (markets expect large price moves more often than a constant volatility model implies). To address these limitations, \citet{K2005} and \citet{L2007} incorporate the so-called Heston stochastic volatility model \citep{H1993} in their work.  In its turn, Heston model assumes that the process describing the price volatility of the underlying asset is no longer constant, and follows the relation $\xi(t) = \sqrt{v_t}\,$, where the variance $v_t$ itself is another random process. This inclusion of stochastic volatility makes the problem more realistic, with the caveat that Merton's closed-form solution is no longer valid. Throughout this paper, we refer to Merton's portfolio optimization problem under Heston stochastic volatility as the Merton--Heston problem.

Solving the Merton--Heston problem in closed-form has so far required forfeiting the assumption of intermediate consumption. \citet{KO1996} obtained an analytical solution to an
extension of Merton's problem in which the risk premium, rather than the
volatility, is stochastic, and follows an Ornstein--Uhlenbeck process.
\citet{K2005} solved a Merton--Heston problem by deriving a candidate solution and providing a verification result that established its optimality. Furthermore, \citet{L2007} embedded both models as special cases of a more general portfolio optimization framework, while \citet{BL2013} and \citet{ZT2013} extended the Merton--Heston framework to multivariate stochastic volatility models. None of these cited studies, however, allows for the investor to perform intermediate consumption, and thus optimize only for the investment decision between risky and risk-free assets. The one analytical result present in the literature that allows for the effect of consumption \citep{WCF2017} does so by assuming perfect correlation between the asset price and its variance. As a result, the two Brownian motions driving them coincide, reducing Heston's two-factor dynamics to a single source of randomness (thus making this problem more similar to the classic, constant volatility one discussed above). The lack of a known, closed-form investment-consumption solution has been the motivation behind several numerical investigations. These include an analytical approximation \citep{ZG2016}, a finite-difference method \citep{GZ2020}, and a neural network-based policy learning approach \citep{CG2021} for solving the Merton--Heston problem.

The analytical tractability or the numerical formulation of the solutions in all of the aforementioned papers relies on a common, specific assumption, which is that the risk premium grows linearly with the variance,\textit{ i.e.,} $\mu-r=\bar{\lambda} v_t$ for some $\bar{\lambda} \in \mathbb{R}$, making the Sharpe ratio $(\mu-r)/\sqrt{v_t} \propto \sqrt{v_t}$. Under this assumption, the market keeps incentivizing the investor to hold the risky asset as volatility rises, neutralizing the risk aversion of the investor, even in the middle of a crisis. In fact, it has been shown that the risk premium is far more stable than the volatility \citep{MM2017}, and investors tend to de-risk when the market is volatile. Therefore, treating $\mu - r$ as a constant \citep{M1980} becomes the natural alternative, but it results in the elimination of the assumption that allows the problem to become tractable. Proportionality of the risk premium is what allows the problem to have an exponential-affine solution, in which the value function is an exponential with exponent linear in the variance. Once the risk premium is held constant, that structure is lost. In \citet{BM2016}, the only exact result available under a constant premium, a solution to the Merton--Heston problem is proposed in terms of Whittaker functions (solutions of Whittaker's differential equation). A numerical counterpart to that of \citet{BM2016} appears in \citet{KP2024}. Again, both of these works achieve tractability only by dropping intermediate consumption. The works that do retain consumption in this setting, namely \citet{ChV2005} and \citet{SCM2017}, do so by forfeiting the standard Heston variance dynamics, modeling the precision $1/v_t$ and the log-volatility rather than $v_t$ directly.  We summarize the aforementioned contributions in Table~\ref{tab:lit-classification}. To the best of the authors' knowledge, there are neither closed-form solutions nor numerical solutions to the Merton--Heston problem in the current literature that consider both intermediate consumption and a constant risk premium simultaneously, which is the subject of investigation of this paper.

\begin{table}[htbp]
\centering
\renewcommand{\arraystretch}{2.0}
\setlength{\tabcolsep}{10pt}
\setlength{\arrayrulewidth}{0.3mm} 
\arrayrulecolor{black!70}
\begin{tabular}{|>{\centering\arraybackslash}m{2.0cm}|m{5.5cm}|m{4.5cm}|}
\hline
\rowcolor{gray!10}
 & \centering\textbf{No Consumption} & \multicolumn{1}{c|}{\textbf{With Consumption}} \\
\hline
\cellcolor{gray!10}\shortstack{Variable \\risk premium} &
\citet{KO1996}\textsuperscript{$\boldsymbol{\star}$} \newline
\citet{K2005} \newline
\citet{L2007} \newline
\citet{BL2013} \newline
\citet{ZT2013} &
\citet{WCF2017}\textsuperscript{$\boldsymbol{\star}$} \newline
\citet{ZG2016}\textsuperscript{$\boldsymbol{\dagger}$} \newline
\citet{GZ2020}\textsuperscript{$\boldsymbol{\dagger}$} \newline
\citet{CG2021}\textsuperscript{$\boldsymbol{\dagger}$} \\
\hline
\cellcolor{gray!10}\shortstack{Constant \\ risk premium} &
\citet{BM2016} \newline
\citet{KP2024}\textsuperscript{$\boldsymbol{\dagger}$} &
\citet{ChV2005}\textsuperscript{$\boldsymbol{\star}$} \newline
\citet{SCM2017}\textsuperscript{$\boldsymbol{\star}$} \\
\hline
\multicolumn{3}{|c|}{\small
  $\boldsymbol{\star}$~=~Variance dynamic is not standard Heston \qquad
  $\boldsymbol{\dagger}$~=~Numerical solution}\\
\hline
\end{tabular}
\caption{Literature classification on Merton's problem with stochastic coefficients.}
\label{tab:lit-classification}
\end{table}

%\noindent \textcolor{darkgray}{\hrulefill}
In particular, in this paper, we propose a neural network (NN)-based method for approximating the solution to the Merton--Heston stochastic OCP with consumption and constant risk premium. The approximation is valid over a range of initial wealth and volatility values rather than for a single fixed initial state. While initial condition-dependent OCP approximations were studied previously for deterministic OCPs (see, \textit{e.g.}, \citep{NFG2022, NFG2025, RN2025}) and stochastic OCPs \citep{NG2023} (for a Bass diffusion model), the solution technique we develop in this paper differs from these in some fundamental ways. The aforementioned works employ classic (finite) Fourier series as surrogate functions and optimize the transcribed objective functional (and the underlying constraints of the OCP) with respect to the Fourier coefficients that parameterize the problem's state variables and (optimal) control laws. Thus, from a numerical optimal control perspective, such works employ a direct approach, culminating with the solution of a (transcribed) nonlinear optimization problem. In this paper, however, we adopt an indirect approach. Instead of solving a nonlinear optimization problem derived by direct transcription, we numerically solve the Hamilton--Jacobi--Bellman (HJB) equation derived from the Merton--Heston OCP. The HJB equation is a partial differential equation in terms of the so-called value function, which provides us with the optimal cost of the underlying OCP as a function of the system's initial state (wealth and volatility), under the actuation of the optimal controller (optimal portfolio weight and consumption). Specifically, we train an NN to approximate the value function of the associated HJB equation, given a range of initial conditions, by incorporating Bellman's principle of optimality (BPO) into a (parameterized) loss function that is constructed so as to provide an approximate solution to this HJB equation upon its minimization. In other words, we parametrize the value function (and thus the induced optimal control solutions) by an NN and train it by minimizing a loss function constructed by penalizing the deviation from satisfying the HJB equation and the associated terminal condition. Alongside standard multilayer perceptrons (MLPs), we employ a recently developed NN architecture called the Fourier Learning Machine (FLM), introduced in \citet{RMN2025}. FLMs can directly represent a non-harmonic Fourier series, learning the frequencies, phase-shifts, and amplitudes of sinusoidal basis functions used to approximate a desired, non-periodical target function. It has been shown empirically in \citet{RMN2025} that such neural models can often outperform traditional NN architectures in function approximation tasks such as the one of concern in this paper, justifying their appearance in this work. 

After the introduction of physics-informed neural networks (PINNs) \citep{RPK2019}, NN-based methods have become popular for solving nonlinear PDEs such as HJB equations. While these approaches have been shown to provide good approximations of HJB solutions, they share a limitation. In practice, NNs are trained using samples from a finite region of the input space, whereas HJB equations are generally defined on unbounded domains. As a consequence, solving HJB equations on a truncated domain requires specifying an appropriate boundary condition. However, for problems like Merton--Heston, no natural and financially meaningful boundary condition exists on the truncated domain. Recently, it has been shown in \citet{CHJS2026} that one may construct an artificial boundary condition on the finite domain. Even though this approach might work in their specific setting, it lacks financial justification when applied in the context of the Merton--Heston problem. The deep BSDE (backward stochastic differential equation) method \citep{HJ2017, HJE2018} and another subsequent study \citep{NGK2021} avoid boundary conditions by generating training data along simulated SDE paths. Both of these approaches are heavily dependent on trajectory-based sampling which restricts the solution to a specific initial condition. Our NN-based method, on the other hand, treats the Merton--Heston problem without any boundary condition on the HJB or trajectory-based simulation, yet it keeps the solution valid across a range of initial conditions. We do so by using a special feature of the problem and the distributional properties of the variance process to justify restricting it to a bounded rectangular domain. Finally, we evaluate the resulting solution against exact benchmarks where available, and by self-consistency checks otherwise. The main contributions of this paper are listed below:
\begin{enumerate}
    \item We provide the first numerical solution to the Merton--Heston portfolio optimization problem with both intermediate consumption and a constant risk premium.

    \item Unlike existing neural solvers, we propose an NN-based approximation technique for the Merton--Heston problem that does not require trajectory-based sampling or artificial boundary conditions.
    
    \item We propose a method that produces a solution to the Merton--Heston problem that is valid for arbitrary initial conditions within a given range of wealth and market volatility (as opposed to trajectory-based solvers such as the deep BSDE method, whose solutions  are restricted to a single, fixed initial condition, and grid-based methods such as finite-differences, whose solutions are available only at the grid points and require a numerical treatment at the domain boundaries).
    
    \item Building on the aforementioned initial condition-dependent solution framework, we extend it to a non-trivial stochastic control problem by generalizing the fixed-frequency Fourier surrogates present therein to the framework of FLMs, and replace the direct methods also employed in these previous works by an indirect approach that relies on dynamic programming's BPO. 
\end{enumerate}
The remainder of the paper is organized as follows: Section~\ref{sec:preliminaries} reviews some mathematical preliminaries used throughout the paper. Section~\ref{sec:problem} formally states the Merton--Heston problem and derives its associated HJB equation and the terminal boundary condition. Section~\ref{sec:NN_training} briefly introduces the FLM, the physics-informed-style training loss, and the computational domain within which our experiments are designed. Section~\ref{sec:numerical_approx} presents numerical experiments validating the learned solutions, and Section~\ref{sec:conclusion} concludes the paper with a qualitative assessment of the results found herein followed by a short discussion on potential directions of future work.

% ==============================================================
\section{Mathematical preliminaries}
\label{sec:preliminaries}
% ==============================================================
In this section, we review some of the fundamental concepts relevant to the Merton--Heston problem discussed in Section~\ref{sec:problem}. We begin with the Heston stochastic volatility model \citep{H1993}, followed by a brief overview of the Cox--Ingersoll--Ross (CIR) process \citep{CIR1985} and the Feller condition \citep{F1951}. Together, these concepts will provide the reader with a good understanding of the state dynamics of the stochastic OCP, while the discussion on Constant Relative Risk Aversion (CRRA) utility \citep{MWG1995} at the end of this section will help formalize and justify the objective function of the Merton--Heston problem.

\begin{figure}[htbp]
    \centering
    \begin{minipage}{0.48\textwidth}
        \centering
        \includegraphics[width=\textwidth]{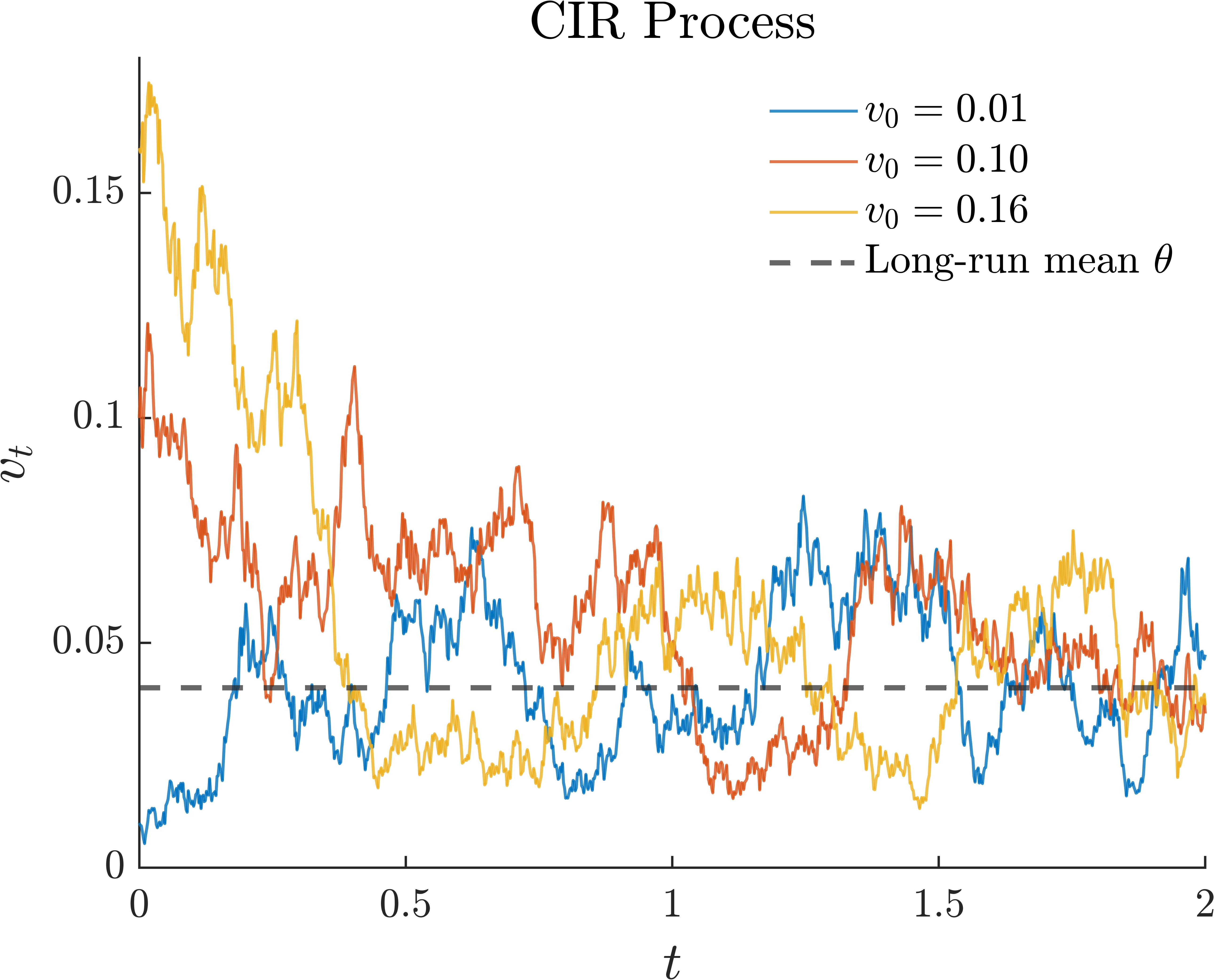}
        \caption{Sample paths of the CIR process from different initial conditions with parameters: $\kappa = 5$, $\theta = 0.04$, $\sigma = 0.3$.}
        \label{fig:CIR}
    \end{minipage}
    \hfill
    \begin{minipage}{0.48\textwidth}
        \centering
        \includegraphics[width=\textwidth]{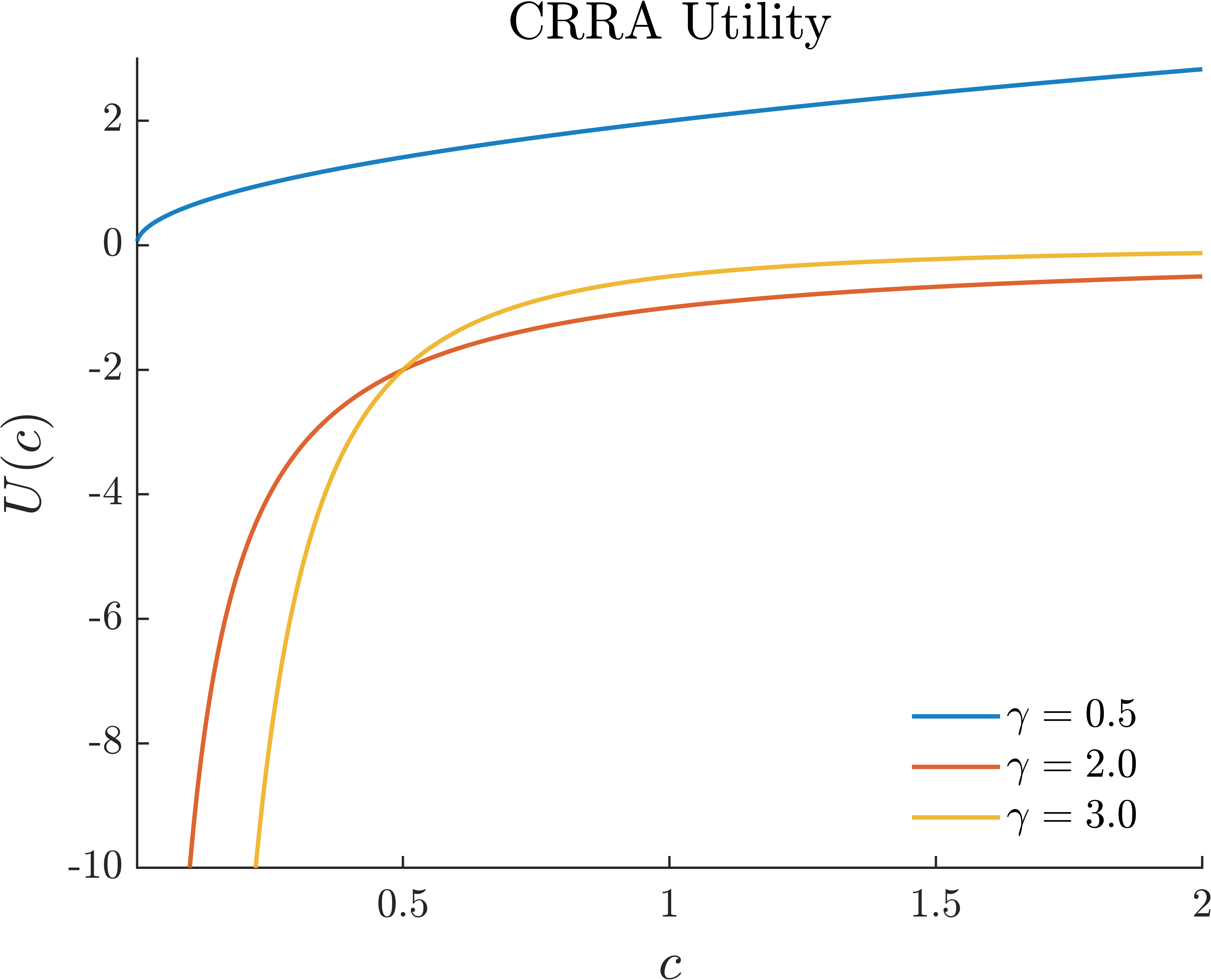}
        \caption{CRRA utility for different values of the coefficient of relative risk aversion $\gamma$.\\}
        \label{fig:CRRA}
    \end{minipage}
\end{figure}

Steven L. Heston generalized the classical Black--Scholes dynamics in \cref{eq:mertons_dynamic} by representing the evolution of the price of an asset as
\begin{align}
  \frac{dS_t}{S_t} = \mu\,dt + \sqrt{v_t}\,dW_t^S,
  \label{eq:price}
\end{align}
where the variance process $v_t$ satisfies a CIR process defined by the SDE
\begin{align}
  dv_t = \kappa(\theta - v_t)\,dt + \sigma\sqrt{v_t}\,dW_t^v.
  \label{eq:cir}
\end{align}
The two terms on the right-hand side of~\cref{eq:cir} are, respectively, called the drift and diffusion terms, and  $W_t^v$ is a standard Brownian motion driving the variance process. Following a CIR process, the variance $v_t$ has a mean-reverting property, \textit{i.e.,} the process is continuously attracted toward a long-run average, which is dictated entirely by the drift coefficient $\kappa(\theta-v_t)$, where $\theta > 0$ is the long-run mean that the process reverts to, and $\kappa > 0 $ is the mean-reversion speed that controls how quickly the correction happens. When $v_t > \theta$, the factor $(\theta - v_t)$ is negative, pushing $v_t$ downward and when $v_t < \theta$, it forces $v_t$ upward. Additionally, a large $\kappa$ drives the process back to $\theta$ quickly, while a small $\kappa$ does so slowly, and by setting the diffusion term to zero, the CIR process reduces to a deterministic ODE whose solution gives the mean-reverting trajectory of the system. Finally, the diffusion coefficient $\sigma \sqrt{v_t}$ adds random fluctuations around this mean-reverting trajectory where $\sigma > 0$ determines the size of these fluctuations. Figure~\ref{fig:CIR} shows sample paths of the CIR process from several initial values, all drifting toward the long-run mean $\theta$.

Because the Heston model in~\cref{eq:price,eq:cir} contains the square root of the variance process, $v_t$ must remain non-negative for the dynamics to be well-defined. While the CIR process is inherently non-negative, strict positivity requires the model parameters to satisfy
\begin{align}
     2\kappa\theta \geq \sigma^2,
     \label{eq:feller}
\end{align}
known as the \textit{Feller condition} \citep{F1951}, which guarantees that the inward drift is strong enough relative to the diffusion noise near $v_t = 0$ so that the process is always driven back into the positive region before becoming zero. When the condition holds, $v_t>0$ almost surely for all $t>0$ whenever $v_0 > 0$. In practice, the model parameters $\mu$, $\kappa$, $\theta$, and $\sigma$ are estimated from historical data by finding the best parameters that make the model trajectory match the observed data using maximum likelihood estimation \citep{AK2007}.

With the asset price and variance dynamics of Heston model defined, we now review the CRRA utility that will compose the objective function of the Merton--Heston problem. From the point of view of portfolio optimization, a utility function $U \colon (0, \infty) \mapsto \mathbb{R}$ measures how an investor's satisfaction changes with consumption (or terminal wealth). Among the many utility functions, we adopt the CRRA family, commonly encountered in the Merton--Heston literature \citep{M1969, M1971, K2005, L2007, BM2016}. CRRA utility assumes that an investor's aversion to risk, when measured as a percentage change in wealth, remains constant as wealth grows and is defined by
\begin{equation}
    \label{eq:utility}
    U(c) = \dfrac{c^{1-\gamma}}{1-\gamma} \, ,
\end{equation}
where $\gamma > 0$ ($\gamma \neq 1$) determines the investor's aversion to risk. The utility function defined in~\cref{eq:utility} is increasing and concave, with first derivative $U'(c) = c^{-\gamma} > 0$ and second derivative $U''(c) = -\gamma\, c^{-\gamma-1} < 0$. Since $U'>0$, more consumption is always preferred. Since $U''<0$, each additional unit adds less satisfaction than the last, so marginal utility falls as consumption grows. A larger $\gamma$ means the investor is more willing to accept a lower expected return in exchange for reduced risk. When $\gamma \to 0$ the investor approaches risk neutrality, caring only about the expected return. As $\gamma \to \infty$, the investor becomes so averse to risk that they avoid any exposure to uncertainty, regardless of how low its return may be. Figure~\ref{fig:CRRA} plots the CRRA utility for different values of $\gamma$.

Next, we present the Merton--Heston problem and derive the corresponding HJB equation and terminal condition.
% ==============================================================
\section{The Merton--Heston portfolio problem}
\label{sec:problem}
% ==============================================================
Consider a financial market consisting of a risk-free asset with constant rate of return $r>0$ and a risky asset whose price $S_t$ and variance $v_t$ jointly 
follow the Heston stochastic volatility model in~\cref{eq:price,eq:cir}. The two Brownian motions $W^S_t$ and $W^v_t$ have correlation coefficient $\rho \in (-1,1)$, \textit{i.e.,} $d\langle W^S, W^v\rangle_t = \rho\,dt$. Suppose an investor has an initial wealth $x_0>0$ and at each 
instant allocates a fraction $\pi_t \in \mathbb{R}$ of wealth to the risky asset, 
investing the remaining fraction $(1-\pi_t)$ in the risk-free asset. Following the standard Merton literature, we leave $\pi_t$ unconstrained, permitting short-selling ($\pi_t < 0$) and borrowing ($\pi_t > 1$). Alongside investing, the investor continuously withdraws wealth to consume at a rate $c_t \geq 0$. Over a small time interval $dt$, the invested wealth earns the risk-free return on the $(1-\pi_t)$ portion and the risky return on the $\pi_t$ portion, while consumption withdraws $c_t\,dt$ from the total. The change in wealth is therefore the gain from the portfolio minus the amount withdrawn for consumption and is written as
\begin{align*}
  dx_t 
  &= (1-\pi_t)x_t\,r\,dt 
   \,+\, \pi_t x_t\,\frac{dS_t}{S_t} 
   \,-\, c_t\,dt \\
  &= (1-\pi_t)x_t\,r\,dt 
   \,+\, \pi_t x_t\bigl(\mu\,dt + \sqrt{v_t}\,dW_t^S\bigr) 
   \,-\, c_t\,dt \quad \text{(by \cref{eq:price}).}
\end{align*}
After reordering terms,  the wealth dynamics together with the variance process yield the controlled system
\begin{align}
  dx_t &= \bigl[r x_t + \pi_t x_t(\mu - r) - c_t\bigr]\,dt
         + \pi_t x_t\sqrt{v_t}\,dW_t^S, \label{eq:wealth}\\
  dv_t &= \kappa(\theta - v_t)\,dt + \sigma\sqrt{v_t}\,dW_t^v.
  \label{eq:var}
\end{align}
Here, $x_t$ and $v_t$ denote the state variables with initial values $(x_0, v_0)$, where $x_0, v_0 > 0$. The control variables are the portfolio weight $\pi_t$ and the consumption rate $c_t$, which are chosen by the investor at each instant. The admissible control set $\cA$ consists of all control pairs 
$(\pi_t, c_t)$ such that $c_t\geq 0$ and the wealth process $x_t$ 
remains strictly positive almost surely on $[0,T]$. The investor's goal is to choose admissible controls $(\pi_t, c_t)$ that maximize expected discounted utility from consumption and terminal wealth, both evaluated
under the CRRA utility discussed in Section~\ref{sec:preliminaries} with the same risk aversion $\gamma>0$, $\gamma\neq 1$. For a given admissible pair $(\pi, c)\in\cA$, the objective function under initial state $(x_0,v_0)$ is
\begin{equation} \label{eq:objective}
  J(x_0,v_0;\pi,c)
  = \E_{x_0,v_0}\!\left[
    \int_0^T e^{-\delta s}\,U(c_s)\,ds
      + e^{-\delta T}\,U(x_T)
    \right],
\end{equation}
where $\delta\geq 0$ is the discount rate, $\E_{x_0,v_0}$ is expectation over the paths of dynamics given by~\cref{eq:wealth,eq:var} started at $(x_0,v_0)$. We also define the value function for a generic starting state $(x,v)$ at time $t$ as the maximal expected discounted utility attainable over all admissible controls, given by
\begin{equation}
  V(t,x,v)
  = \sup_{(\pi,\,c)\,\in\,\cA}
    \E_{t,x,v}\!\left[
    \int_t^T e^{-\delta(s-t)}\,U(c_s)\,ds
      + e^{-\delta(T-t)}\,U(x_T)
    \right].
  \label{eq:value}
\end{equation}
Under standard regularity conditions \citep{FS2006}, the value function $V(t,x,v)$ is the unique solution of the HJB equation
\begin{equation}
  0 = V_t - \delta V + \sup_{\pi,\,c} \mathcal{H}(t,x,v,\pi,c;V).
  \label{eq:hjb_compact}
\end{equation}
$\mathcal{H}$ is called the Hamiltonian of the HJB equation and can be written as,
\begin{equation}
  \mathcal{H}(t,x,v,\pi,c;V)
  = U(c) + \boldsymbol{f}^{\top}\nabla V
    + \tfrac{1}{2}\operatorname{Tr}\!\left(\boldsymbol{\Sigma}\boldsymbol{R}\boldsymbol{\Sigma}^{\top}\,\nabla^2 V\right),
  \label{eq:ham_general}
\end{equation}
where $\boldsymbol{f} = \bigl(rx + \pi x(\mu-r) - c,\ \kappa(\theta-v)\bigr)^{\top}$
is a vector of the drift coefficients of the state dynamics in~\cref{eq:wealth,eq:var},
and $\nabla V$ and $\nabla^2 V$ are the gradient and Hessian of $V$ in $(x,v)$. $\operatorname{Tr}(\cdot)$ denotes the trace operator, which calculates the sum of the diagonal entries of a square matrix. The diagonal matrix
$\boldsymbol{\Sigma} = \bigl(\begin{smallmatrix} \pi x\sqrt{v} & 0 \\ 0 & \sigma\sqrt{v} \end{smallmatrix}\bigr)$
holds the diffusion coefficients of the state dynamics in~\cref{eq:wealth,eq:var}, and
$\boldsymbol{R} = \bigl(\begin{smallmatrix} 1 & \rho \\ \rho & 1 \end{smallmatrix}\bigr)$
is the correlation matrix of the Brownian motions $(W^S_t, W^v_t)$, so that
$\boldsymbol{\Sigma}\boldsymbol{R}\boldsymbol{\Sigma}^{\top}$ is the instantaneous
covariance of the state. Substituting $\boldsymbol{f}$, $\boldsymbol{\Sigma}$, $\boldsymbol{R}$, and the utility $U(c)$ from~\cref{eq:utility} into~\cref{eq:ham_general} and expanding the trace gives
\begin{equation}
\begin{aligned}
  \mathcal{H}(t,x,v,\pi,c;V)
  = \frac{c^{1-\gamma}}{1-\gamma}
    &+ \bigl[rx + \pi x(\mu-r) - c\bigr]\Vx
     + \kappa(\theta-v)\Vv \\
    &+ \tfrac{1}{2}\pi^2 x^2 v\,\Vxx
     + \tfrac{1}{2}\sigma^2 v\,\Vvv
     + \pi x\sigma v\rho\,\Vxv.
\end{aligned}
\label{eq:hamExpanded}
\end{equation}
All subscripts on $V$ denote partial derivatives, so that
$\Vx=\partial V/\partial x$, $\Vxx=\partial^2 V/\partial x^2$, and
$\Vxv=\partial^2 V/\partial x\,\partial v$, and similarly for the
remaining terms. Substituting this Hamiltonian into~\cref{eq:hjb_compact}, we have the full HJB equation as
\begin{equation}
\begin{aligned}
    0 = \Vt - \delta V
    + \sup_{\pi,\,c}\Big\{
        \frac{c^{1-\gamma}}{1-\gamma}
        + \bigl[rx + \pi x(\mu-r) - c\bigr]\Vx
        &+ \kappa(\theta-v)\Vv \\
        &+ \tfrac{1}{2}\pi^2 x^2 v\,\Vxx
        + \tfrac{1}{2}\sigma^2 v\,\Vvv
        + \pi x\sigma v\rho\,\Vxv
      \Big\},
\end{aligned}
\label{eq:hjbV}
\end{equation}
on $(t,x,v)\in[0,T)\times\Rp\times\Rp$, subject to the terminal condition
\begin{equation}
  V(T,x,v) = \frac{x^{1-\gamma}}{1-\gamma}.
  \label{eq:termV}
\end{equation}
The supremum in HJB~\cref{eq:hjbV} is strictly concave in $c$ since $\gamma>0$ by assumption, and strictly concave in $\pi$ wherever $\Vxx<0$. Differentiating the Hamiltonian in~\cref{eq:hamExpanded} with respect to $c$ and $\pi$ and setting each derivative to zero gives the first-order conditions (FOCs) that determine the optimal controls
\begin{align}
  \cstar
  &= \Vx^{-1/\gamma},
  \label{eq:cstarV} \\
  \pistar
  &= -\frac{(\mu-r)\Vx + \sigma v\rho\,\Vxv}{xv\,\Vxx}
   = \frac{(\mu-r)\Vx}{-xv\,\Vxx}
     + \frac{-\sigma v\rho\,\Vxv}{xv\,\Vxx}.
  \label{eq:pistarV}
\end{align}
\Cref{eq:cstarV,eq:pistarV} are necessary and sufficient when $\Vxx<0$, \textit{i.e.},  when the value function is concave in wealth.

We approximate the value function of the HJB~\cref{eq:hjbV} with an NN. Three
properties of the equation make this NN approximation difficult in its present form. First, it lives on a
three-dimensional domain in $(t,x,v)$, so training an NN would require domain truncation (and boundary condition) in both wealth and variance dimensions. Second, the optimal
controls in~\cref{eq:cstarV,eq:pistarV} are valid only where $V$ is concave in
wealth, which an approximate solution need not satisfy. Third, those controls divide
by $\Vx$ and $\Vxx$, either of which a partially trained NN can drive toward zero, making
the recovered controls become unbounded. To remove these difficulties, we express the value function in terms of another function $h$ using the homogeneity of CRRA utility, do a log-transform $g = \log h$ and rewrite HJB~\cref{eq:hjbV} in terms of this new log-value function $g$. Doing so, we remove the wealth dimension entirely, guarantee the concavity of $V$ and ensure well-behaved control approximation by construction.

Because $U(\alpha c) = \alpha^{1-\gamma}U(c)$ and the wealth dynamics in~\cref{eq:wealth} are linear in $x$, the value function is multiplicatively separable in wealth \citep{M1969, M1971, K2005} and takes the form
\begin{equation}
    V(t,x,v) = \frac{x^{1-\gamma}}{1-\gamma}\,h(t,v),
    \label{eq:ansatz}
\end{equation}
where $h:[0,T]\times\Rp\to\R$ satisfies $h(T,v)=1$ for all $v>0$. Since $x>0$ and $\gamma>0$, we have $\Vxx=-\gamma x^{-\gamma-1}h$, so the concavity $\Vxx<0$ required for the sufficiency of the FOCs holds if and only if $h>0$. To guarantee $h>0$ for any NN output, we take the log-transform
\begin{equation}
  h(t,v) = e^{g(t,v)},
  \qquad g(t,v) = \log h(t,v),
  \label{eq:logtrans}
\end{equation}
where $g:[0,T]\times\Rp\to\R$ is an unconstrained real-valued function. This transformation is a bijection between 
$\{h:[0,T]\times\Rp\to\Rp\}$ and
$\{g:[0,T]\times\Rp\to\R\}$, so
the separable ansatz in~\cref{eq:ansatz} is exactly equivalent to the form
\begin{equation}
    V(t,x,v) = \frac{x^{1-\gamma}}{1-\gamma}\,e^{g(t,v)}.
    \label{eq:ansatz_logtrans}
\end{equation}
Let the subscripts on $g$ denote partial derivatives in the same way as $V$, so $\gtt=\partial g/\partial t$, $\gv=\partial g/\partial v$, and $\gvv=\partial^2 g/\partial v^2$. Computing the partial derivatives of~\cref{eq:ansatz_logtrans}, we get
\[
\Vx = x^{-\gamma}e^{g},\quad
\Vxx = -\gamma x^{-\gamma-1}e^{g},\quad
\Vv = \frac{x^{1-\gamma}}{1-\gamma}e^{g}\gv,\quad
\Vxv = x^{-\gamma}e^{g}\gv,\quad
\Vvv = \frac{x^{1-\gamma}}{1-\gamma}e^{g}\bigl(\gvv+\gv^2\bigr).
\]
Rewriting the consumption control as the consumption-to-wealth ratio $u_t = c_t/x_t$, so $c_t = u_t x_t$, and substituting the ansatz from~\cref{eq:ansatz_logtrans} into the HJB~\cref{eq:hjbV} then gives the reduced HJB for $g(t,v)$
\begin{equation}\label{eq:hjbG}
    \begin{aligned}
    0 = \frac{g_t-\delta}{1-\gamma}
      + \sup_{\pi,\,u}\Bigg\{
          \frac{u^{1-\gamma}}{1-\gamma}\,e^{-g}
          + \big[r+\pi(\mu-r)-u\big]
          &+ \frac{\kappa(\theta-v)}{1-\gamma}\,g_v \\
          &- \tfrac{1}{2}\gamma\pi^{2}v
          + \frac{\sigma^{2}v}{2(1-\gamma)}\big(g_{vv}+g_v^{2}\big)
          + \pi\sigma v\rho\,g_v
        \Bigg\},
    \end{aligned}
\end{equation}
on $(t,v)\in[0,T)\times\Rp$. Terminal condition given by~\cref{eq:termV} becomes
\begin{equation} \label{eq:termG}
g(T,v) = 0,\quad v\in\Rp,
\end{equation}
and FOCs give
\vspace{-0.25cm}
\begin{align}
  \ustar(t,v) &= e^{-g/\gamma},
  \label{eq:ustarG} \\[4pt]
  \pistar(t,v)
  &= \frac{\mu-r}{\gamma v}
   + \frac{\sigma\rho}{\gamma}\,\gv.
  \label{eq:pistarG}
\end{align}

These controls no longer divide by $\Vx$ or $\Vxx$, so they stay well-behaved for any $g$ the NN produces. The remainder of the paper works with the $g$-formulation, the reduced HJB~\cref{eq:hjbG} with terminal condition and controls in~\cref{eq:termG,eq:ustarG,eq:pistarG}. We now introduce the machine learning framework used to approximate $g$.

\section{Neural networks and training}
\label{sec:NN_training}

This section presents the mathematical structures of the two chosen NN architectures: the classic multilayer perceptron (MLP) in Section~\ref{subsec:MLP_architecture} and the Fourier Learning Machine (FLM) in Section~\ref{subsec:FLM_architecture}. We then construct the physics-informed training loss in Section~\ref{subsec:training_loss} with a discussion on the training domain at the end of the section.

\subsection{Multilayer perceptron (MLP)} 
\label{subsec:MLP_architecture}

An MLP with $m$ inputs and a single output is a parameterized function
\(\widehat{g}_{_\text{MLP}}:\mathbb{R}^m \to \mathbb{R}\), consisting of $L \ge 2$ sequential layers of artificial neurons. Let $n_0=m$ denote the input dimension, and let $n_1,\ldots,n_L$ denote  the number of neurons in the successive layers, where layers $1,\ldots,L-1$ are hidden layers and layer $L$ is the output layer with $n_L=1$. Each layer $\ell$ is
associated with a learnable weight matrix $W^{(\ell)} \in \mathbb{R}^{n_\ell \times n_{\ell-1}}$
and bias vector $\mathbf{b}^{(\ell)} \in \mathbb{R}^{n_\ell}$, and the hidden layers apply an elementwise activation function $\psi$ (we use $\tanh$ activation in this paper). For an input vector $\mathbf{z} \in \mathbb{R}^m$, the output of the MLP, denoted
by $\widehat{g}_{_\text{MLP}}(\mathbf{z})$, is obtained by applying an affine transformation to the last hidden-layer activation as follows
\begin{equation}
    \widehat{g}_{_\text{MLP}}(\mathbf{z}) = W^{(L)} \mathbf{a}^{(L-1)} + \mathbf{b}^{(L)},
\end{equation}
where the hidden-layer activations are defined recursively by
\begin{equation}
    \mathbf{a}^{(\ell)} = \psi \left( W^{(\ell)} \mathbf{a}^{(\ell-1)} + \mathbf{b}^{(\ell)} \right),
    \qquad \ell = 1, \dots, L-1, \qquad \mathbf{a}^{(0)} = \mathbf{z}.
    \label{eq:MLP_layer}
\end{equation}
Here, $W^{(L)} \in \mathbb{R}^{1 \times n_{L-1}}$ and $b^{(L)} \in \mathbb{R}$, since the
NN has a single output. The output layer typically uses a linear activation, so $\widehat{g}_{_\text{MLP}}$ is
unconstrained in $\mathbb{R}$. For a given input dimension $m$, we denote the size of an MLP by the vector of hidden-layer widths $(n_1,\ldots,n_{L-1})$.

\subsection{Fourier learning machine (FLM)}
\label{subsec:FLM_architecture}

\begin{figure}
    \centering
    \includegraphics[width=0.5\linewidth]{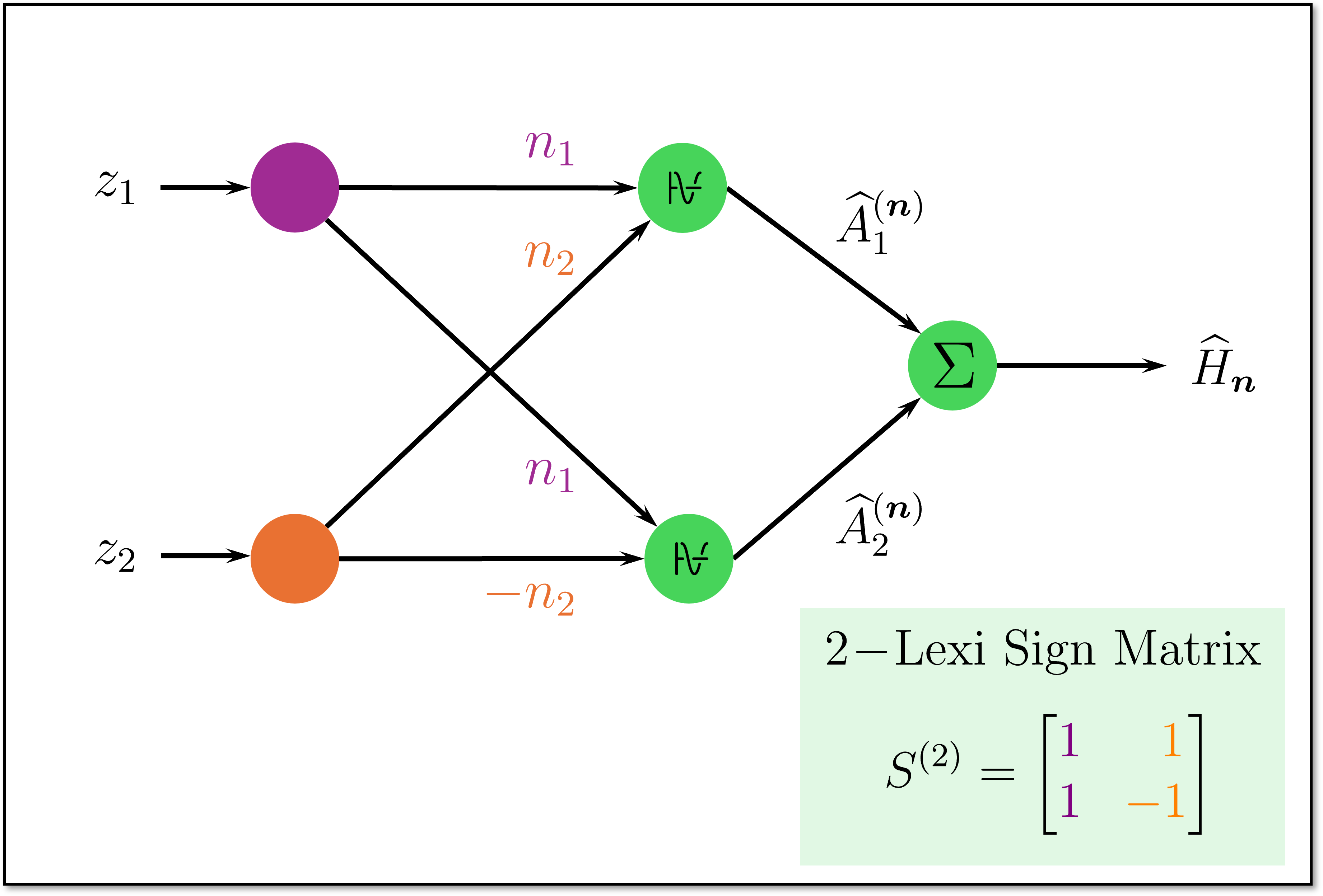}
    \caption{A sub-network associated with frequency vector $\mathbf{n} = (n_1, n_2)$ of an FLM with two inputs. The biases of the hidden neurons are not shown.}
    \label{fig:FLM_Lexi}
\end{figure}

For an input vector $\mathbf{z} \in \mathbb{R}^m$, the FLM~\citep{RMN2025} is composed of $N$ parallel, single hidden layer MLPs called sub-networks. Each sub-network is associated with a learnable frequency vector $\mathbf{n} \in \mathbb{R}^m$, contains $l = 2^{m-1}$ hidden neurons with \textit{cosine} activation function and bias input $-1$, and has scalar output. The output of the FLM, denoted by $\widehat{g}_{_\text{FLM}}(\mathbf{z})$, is the sum of the outputs of these individual sub-networks, \textit{i.e.},
\begin{equation}
    \widehat{g}_{_\text{FLM}}(\mathbf{z}) = \sum_{\mathbf{n} \in \mathcal{N}} \widehat{H}_{\mathbf{n}}(\mathbf{z}),
\end{equation}
where $\mathcal{N}$ is the set of learnable frequency vectors. The output of a single sub-network $\widehat{H}_{\mathbf{n}}(\mathbf{z})$ is defined as
\begin{equation}
    \widehat{H}_{\mathbf{n}}(\mathbf{z}) = \sum_{i=1}^{l} \widehat{A}_{i}^{(\mathbf{n})} \cos \left( (\mathbf{e}^{(i)} \odot \mathbf{n}) \cdot \mathbf{z} - b_{i}^{(\mathbf{n})} \right).
    \label{eq:flm_subnet}
\end{equation}
Here, $\widehat{A}_{i}^{(\mathbf{n})}$ and $b_{i}^{(\mathbf{n})}$ represent the learnable amplitude (hidden-to-output weight) and phase shift (bias) for the $i$-th hidden neuron, respectively. The vector $\mathbf{e}^{(i)}$ corresponds to the $i$-th row of the $m$-Lexi Sign Matrix $S^{(m)} = \left[s_{ij}\right]_{l \times m}$, comprising entries $s_{ij} = (-1)^{\left\lfloor (i-1)2^{j-1} / l \right\rfloor}$ that ensures the implicit representation of a complete separable Fourier basis. The operators $(\odot)$ and $(\cdot)$ denote the Hadamard (element-wise) and dot products respectively. For a given input dimension $m$, the size of an FLM is denoted by $N$, the number of parallel sub-networks. A sub-network of a two-input FLM is illustrated in Figure~\ref{fig:FLM_Lexi}.

\subsection{Training loss and domain}
\label{subsec:training_loss}

Both NNs of Sections~\ref{subsec:MLP_architecture} and \ref{subsec:FLM_architecture} are scalar-valued functions, so either can serve as a surrogate for the reduced log-value function $g$ with the input dimension $m=2$ and input $\mathbf{z}=(t,v)$. We denote this NN surrogate by $\widehat{g}(t,v;\Theta)$, where $\Theta$ is the collection of all learnable parameters of the chosen architecture: the weights and biases $\{W^{(\ell)},\mathbf{b}^{(\ell)}\}$
in the MLP case, and the frequencies, phase shifts, and amplitudes
$\{\mathbf{n},b^{(\mathbf{n})}_i,\widehat{A}^{(\mathbf{n})}_i\}$ in the FLM case. Our goal is to find $\Theta$ for which $\widehat{g}$ satisfies the reduced HJB~\cref{eq:hjbG} together with the terminal condition in \cref{eq:termG} on a finite computational domain
$\mathcal{D}=[0,T]\times\mathcal{V}$, where $\mathcal{V}=[v_{\min},v_{\max}]$. In other words, following the PINN framework
\citep{RPK2019}, we train the NN surrogate by penalizing the violation of~\cref{eq:hjbG,eq:termG} at sampled collocation points on $\mathcal{D}$.

HJB~\cref{eq:hjbG} contains a supremum, which is not directly
usable as a training target. However, the optimal controls
in~\cref{eq:ustarG,eq:pistarG} are available in closed form (in terms of $g$ and $\gv$), so the
supremum can be removed analytically. Replacing $u$ and $\pi$ by their optimal values $u^*$ and $\pi^*$ in \cref{eq:hjbG} 
and multiplying both sides by $(1-\gamma)$ yield the equivalent nonlinear PDE $\mathcal{R}=0$, 
where the residual operator applied to the surrogate is given by
\begin{equation}
  \label{eq:residual}
  \mathcal{R}(t,v;\Theta) \;=\;
  \widehat{g}_t + a(v)\,\widehat{g}_{vv} + b(v)\,\widehat{g}_v
  + q(v)\,\widehat{g}_v^{\,2}
  + \gamma\,e^{-\widehat{g}/\gamma} - c_0(v) ,
\end{equation}
with coefficients
\begin{align}
  \label{eq:coeffs}
  a(v) &= \frac{\sigma^2 v}{2},
  &
  b(v) &= \kappa(\theta-v) + \frac{(1-\gamma)\sigma\rho(\mu-r)}{\gamma},
  \nonumber \\[4pt]
  q(v) &= \frac{\sigma^2 v}{2}\left(1+\frac{(1-\gamma)\rho^2}{\gamma}\right),
  &
  c_0(v) &= \delta - (1-\gamma)r - \frac{(1-\gamma)(\mu-r)^2}{2\gamma v}.
\end{align}
The derivatives $\widehat{g}_t, \; \widehat{g}_v, \; \widehat{g}_{vv}$ are obtained by automatic differentiation
of the surrogate with respect to its inputs. Let $\{(t_i,v_i)\}_{i=1}^{N_r}$ be $N_r$ collocation points 
sampled from the interior of $\mathcal{D}$, and let $\{v_j\}_{j=1}^{N_T}$ be $N_T$ points sampled
from $\mathcal{V}$ at which the terminal condition is imposed. We train the NN, parameterized by $\Theta$, by minimizing a loss function $\mathcal{L}(\Theta)$ which is defined as the weighted sum of the average squared residual at the interior collocation points and the average squared violation of the terminal condition, given by
\begin{equation}
  \label{eq:loss}
  \mathcal{L}(\Theta) \;=\; 
  \lambda_r \, \mathcal{L}_r(\Theta) + 
  \lambda_T \, \mathcal{L}_T(\Theta) \;=\;
  \frac{\lambda_r}{N_r}\sum_{i=1}^{N_r}
    \big|\mathcal{R}(t_i,v_i;\Theta)\big|^2 +
  \frac{\lambda_T}{N_T}\sum_{j=1}^{N_T}
    \big|\widehat{g}(T,v_j;\Theta)\big|^2,
\end{equation}
where $\lambda_r,\lambda_T>0$ are constants. This minimization is performed over $\Theta$ with a gradient-based optimizer, yielding $\Theta^*=\operatorname*{arg\,min}_{\Theta}\mathcal{L}(\Theta)$. The trained surrogate $\widehat{g}(\cdot\,;\Theta^*)$ is then substituted into~\cref{eq:ustarG,eq:pistarG} to recover the optimal consumption and portfolio controls.

\begin{figure}[htbp]
  \centering
  \includegraphics[width=0.50\linewidth]{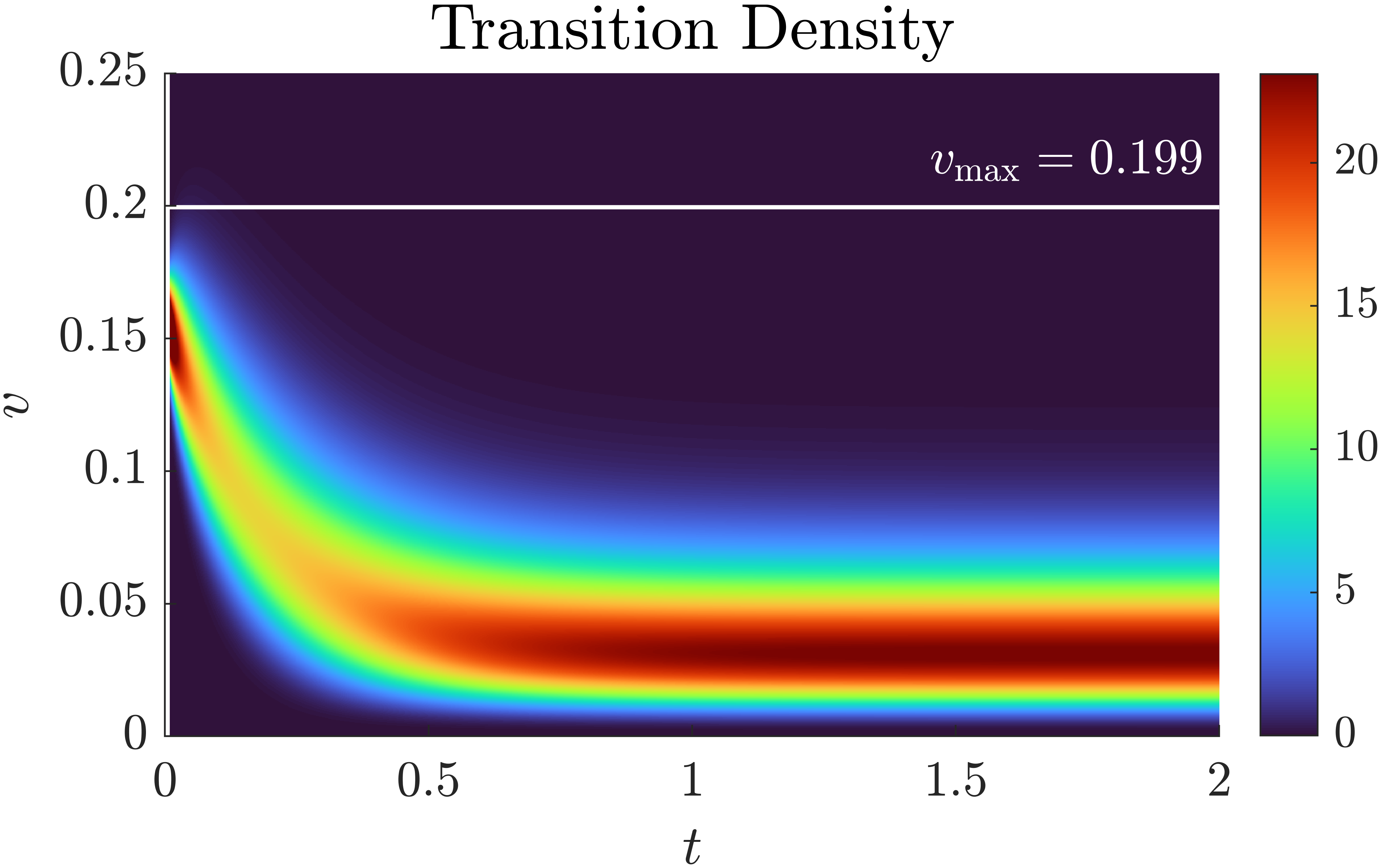}
  \caption{Transition density of the CIR variance for the worst-case start
  $v_0 = v_0^{\max}$, with the boundary $v_{\max}$ shown as a solid white line. Parameters are as fixed in Section~\ref{sec:numerical_approx}, at confidence level $p = 0.996$.}
  \label{fig:cir_density}
\end{figure}

Our goal is to solve the Merton--Heston problem in Section~\ref{sec:problem} for any initial
variance in a prescribed range $[v_0^{\min}, v_0^{\max}]$. Because a variance trajectory started in $[v_0^{\min}, v_0^{\max}]$ spreads to higher levels over $[0,T]$, we train the NNs on a larger compact interval $\mathcal{V} = [v_{\min}, v_{\max}] \supseteq [v_0^{\min}, v_0^{\max}]$ that contains both the initial conditions and the levels the variance reaches. Rather than setting $v_{\max}$ to a guessed large value,
we use the distributional properties of the variance to place $v_{\max}$ where 
the variance is unlikely to lie at any given time, so that any error near $v_t = v_{\max}$ is practically harmless. As the CIR process has full support on $(0,\infty)$ for
every $t>0$, no finite interval is unreachable, and we can only ensure that the
variance is unlikely to exceed $v_{\max}$. Fix a confidence level $p \in (0,1)$. At each $t>0$, the scaled variable
$2\zeta(t)v_t$ follows a noncentral chi-squared distribution \citep{CIR1985},
\begin{equation}
2\zeta(t)\, v_t \sim \chi^2\bigl(d, \text{\textit{\textlambda}}(t; v_0)\bigr), \qquad
\zeta(t) = \frac{2\kappa}{\sigma^2(1 - e^{-\kappa t})}, \qquad
d = \frac{4\kappa\theta}{\sigma^2}, \qquad
\text{\textit{\textlambda}}(t; v_0) = 2\zeta(t)\, e^{-\kappa t} v_0 .
\end{equation}
Let
\begin{equation}
Q(t, v_0; p) = \frac{1}{2\zeta(t)}\, F^{-1}_{\chi^2(d,\,\text{\textit{\textlambda}}(t;v_0))}(p)
\end{equation}
denote the $p$-th quantile of $v_t$ started at $v_0$. Because the CIR process is
stochastically monotone in $v_0$, the largest quantile over $[v_0^{\min}, v_0^{\max}]$ is attained
at $v_0^{\max}$, so we set $v_{\max}$ to the maximum of $Q(t, v_0^{\max}; p)$ over $t \in (0,T]$:
\begin{equation}
v_{\max} = \max_{t \in (0,T]} Q\bigl(t,\, v_0^{\max};\, p\bigr).
\label{eq:v_max_calculation}
\end{equation}
By construction this gives a marginal
guarantee, for every $t \in [0,T]$ and every $v_0 \in [v_0^{\min}, v_0^{\max}]$,
\begin{equation} \label{eq:p_guarantee}
P\bigl(v_t \leq v_{\max}\bigr) \geq p,
\end{equation}
which implies that, at any single time $t$, the variance lies below
$v_{\max}$ with probability at least $p$. Although it does not state that the whole
trajectory stays below $v_{\max}$, this marginal guarantee is still enough for
training. Figure~\ref{fig:cir_density} shows the transition density for the
worst-case start $v_0 = v_0^{\max}$, a probability density in $v$, thus its values
can exceed one, and its mass stays well below $v_{\max}$ at every $t$. By
monotonicity in $v_0$, any smaller start places even less mass there. Once the
NN is trained, a practitioner simulating the controlled system in Eqs.~\eqref{eq:wealth}--\eqref{eq:var} forward under the learned controls may on rare occasions reach a variance outside the trained domain $[v_{\min}, v_{\max}]$, so we hold the control input at the nearest boundary of $\mathcal{V}$,
as in the Monte Carlo check of Section~\ref{sec:general_numerical}.

The lower end $v_{\min}$ is a numerical floor with
$v_{\min} \leq v_0^{\min}$. Under the Feller condition in~\cref{eq:feller} the process stays strictly positive,
so the floor is not a probabilistic bound. Rather, the coefficient $c_0(v)$
in~\cref{eq:residual} has a $1/v$ singularity, so collocation points near the origin
produce residuals that dominate and destabilize training. Setting $v_{\min}$ to a small
positive value keeps the residual well-conditioned across $\mathcal{V}$.

\section{Numerical approximation}
\label{sec:numerical_approx}

In this section, we present a numerical solution to the Merton--Heston problem as presented in Section~\ref{sec:problem} by approximating the reduced log-value function $g$ using the MLP and FLM architectures of Section~\ref{sec:NN_training}, and recovering the optimal consumption and portfolio control solutions from the approximated $g$. We first validate both NNs against two special cases that admit exact solutions: the \citet{K2005} benchmark in Section~\ref{sec:kraft_bench} and the \citet{BM2016} benchmark in Section~\ref{sec:bm_bench}. Then we apply the NNs to the general problem in Section~\ref{sec:general_numerical}, in which a constant risk premium and intermediate consumption are present together and no closed-form solution is available.

The problem parameters are fixed throughout at $\kappa = 5.0$, $\theta = 0.04$, $\sigma = 0.30$, $\rho = -0.70$, and $T = 2.0$, together with a risk-free rate $r = 0.02$, a risk premium $\mu - r = 0.06$, and a discount rate $\delta = 0.03$. We set the coefficient of relative risk aversion $\gamma = 0.5$ as the baseline and also consider $\gamma = 2.0$. These problem parameter values lie within the typical ranges (listed in Table~\ref{tab:param_ranges}) reported in the stochastic volatility and portfolio optimization literature \citep{ZG2016, GZ2020, CG2021, KP2024}, and satisfy the Feller condition in~\cref{eq:feller}. Benchmark-specific values are stated in the corresponding subsections. We choose the initial-variance range $v_0 \in [0.01, 0.16]$ and train the NNs on $\mathcal{V} = [v_{\min}, v_{\max}]$, as discussed in
Section~\ref{subsec:training_loss}. The lower end is fixed at the floor $v_{\min} = 0.005$ and the upper end is obtained from~\cref{eq:v_max_calculation} at confidence level $p = 0.996$, which yields $v_{\max} = 0.199 \approx 0.2$. Therefore, the training domain in the time--variance plane is \( \mathcal{D} = [0,T]\times\mathcal{V} = [0,2.0]\times[0.005,0.2]. \)
\begin{table}[htbp]
\centering
\renewcommand{\arraystretch}{1}
\setlength{\tabcolsep}{10pt}
\begin{tabular}{ccccc}
\toprule
$\kappa$ & $\theta$ & $\sigma$ & $\rho$ & $\mu - r$ \\
\midrule
$1$ to $10$ & $0.02$ to $0.09$ & $0.3$ to $0.6$ & $-0.8$ to $-0.5$ & $0.04$ to $0.08$ \\
\bottomrule
\end{tabular}
\caption{Ranges of the model parameters values reported in the literature.}
\label{tab:param_ranges}
\end{table}

The training set for both NNs is constructed by randomly sampling $N_{r}=2000$ interior
collocation points from $\mathcal{D}$ and $N_{T}=50$ terminal points from $\mathcal{V}$, 
while the test set is a $200 \times 200$ evenly spaced grid in $\mathcal{D}$. To place time and variance on a comparable scale and improve conditioning
during training, both coordinates are then rescaled to $[0, \textnormal{\large \textpi}]$ before being used as inputs to the NNs. This scaling choice is based on the fact that both cosine and $\tanh$ activation functions are non-saturated over this range. The training configuration for every experiment in this section is given in~\ref{app:training}.

% Training was done using the Adam optimizer with the learning
% rate annealed from $10^{-3}$ or $10^{-4}$ to $10^{-5}$ on a cosine schedule over $50{,}000$ epochs and
% gradients clipped at $1.0$. The residual and terminal loss weights $(\lambda_{r},\lambda_{T})$,
% together with the initial learning rate where it differs, are reported with each
% experiment. All reported errors are averaged over ten independent training runs with random
% seeds $42$--$51$.

\subsection{Kraft benchmark}
\label{sec:kraft_bench}
The portfolio optimization problem solved in closed-form by \citet{K2005} arises as a special
case of the Merton--Heston problem considered in this paper, which gives us a way to benchmark the
accuracy of our NN-based approximations against an exact solution. To obtain this special case, we drop the
consumption-dependent terms in~\cref{eq:hjbG} and take the risk premium proportional to the
variance, $\mu-r=\bar{\lambda} v$, in~\cref{eq:hjbG,eq:pistarG}. With consumption absent, the
corresponding optimal control is $\ustar\equiv 0$ rather than the expression
in~\cref{eq:ustarG}. We set $\bar{\lambda} = 1.5$, so that at the long-run variance $v=\theta$ the
risk premium equals $\bar{\lambda}\theta = 0.06$, matching the risk premium of the general problem, and
retain $r=0.02$ and $\delta=0.03$. A detailed derivation of the benchmark problem and its analytical solution is given in~\ref{app:affine}.

% The NNs are trained by minimizing the loss function~\cref{eq:loss}, adapted to the changes above, on the training set with residual and terminal weights $(\lambda_{r},\lambda_{T})=(10,1)$ for the FLM and $(\lambda_{r},\lambda_{T})=(1,2)$ for the MLP, and an initial learning rate of $10^{-3}$ for both. 

\begin{figure}[htbp]
    \centering
    \begin{subfigure}{0.90\linewidth}
        \centering
        \includegraphics[width=\linewidth]{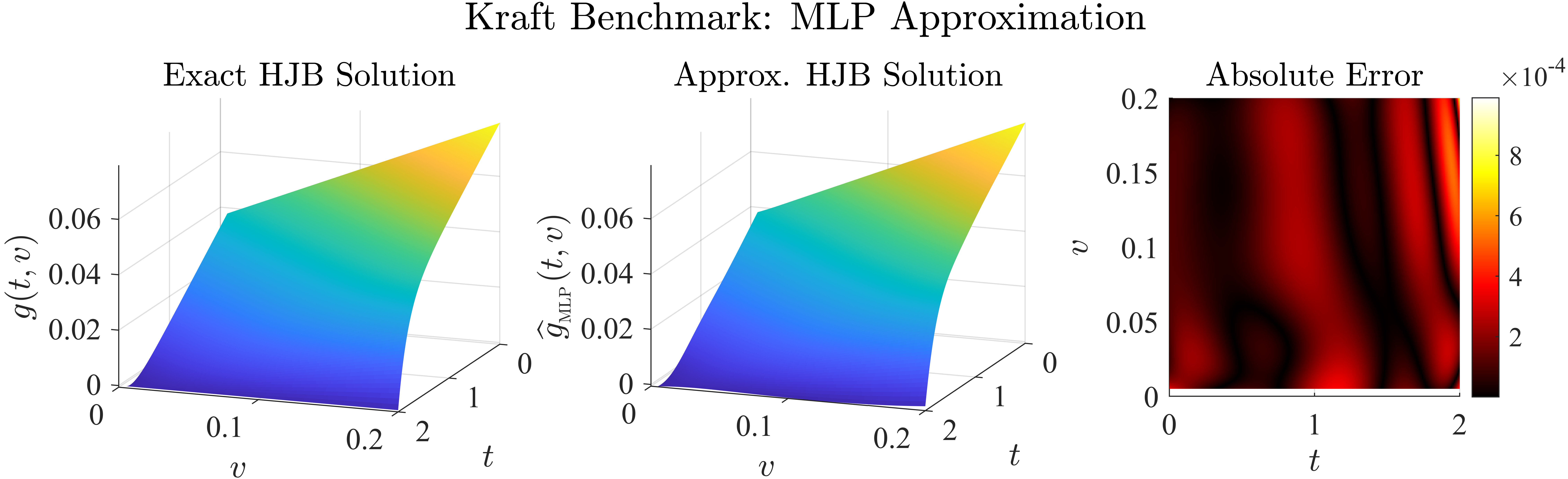}
        \caption{}
        \label{fig:Kraft_MLP_g}
    \end{subfigure}
    \vspace{0.15cm}

    \begin{subfigure}{0.90\linewidth}
        \centering
        \includegraphics[width=\linewidth]{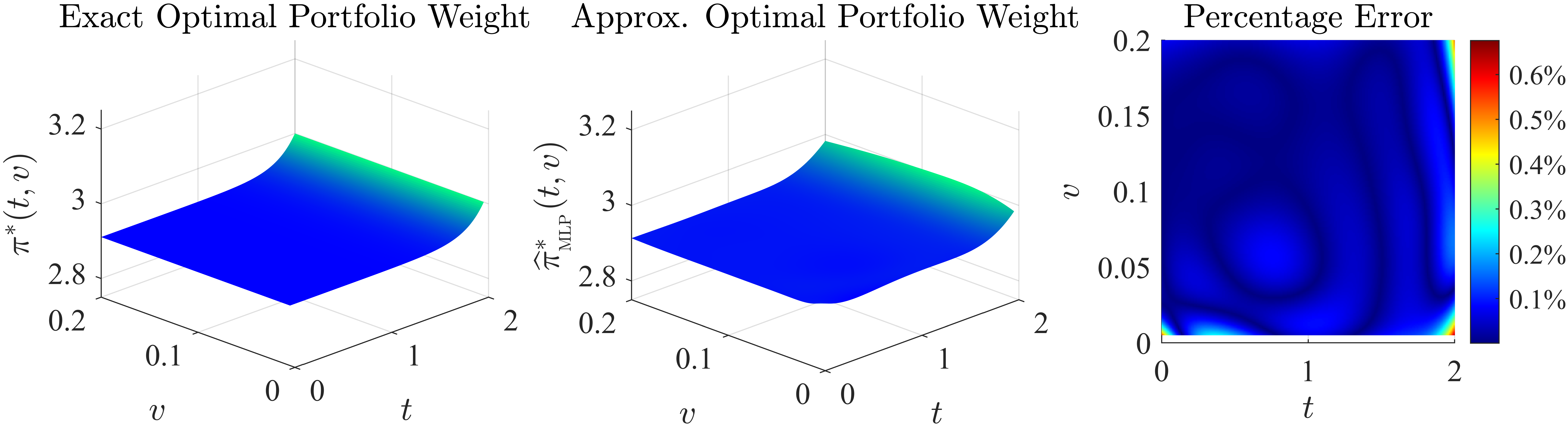}
        \caption{}
        \label{fig:Kraft_MLP_pi}
    \end{subfigure}

    \caption{Exact vs MLP approximation, Kraft benchmark: (a) reduced log-value function and (b) optimal portfolio weight.}
    \label{fig:Kraft_MLP_bench}
\end{figure}

\begin{figure}[htbp]
    \centering
    \begin{subfigure}{0.90\linewidth}
        \centering
        \includegraphics[width=\linewidth]{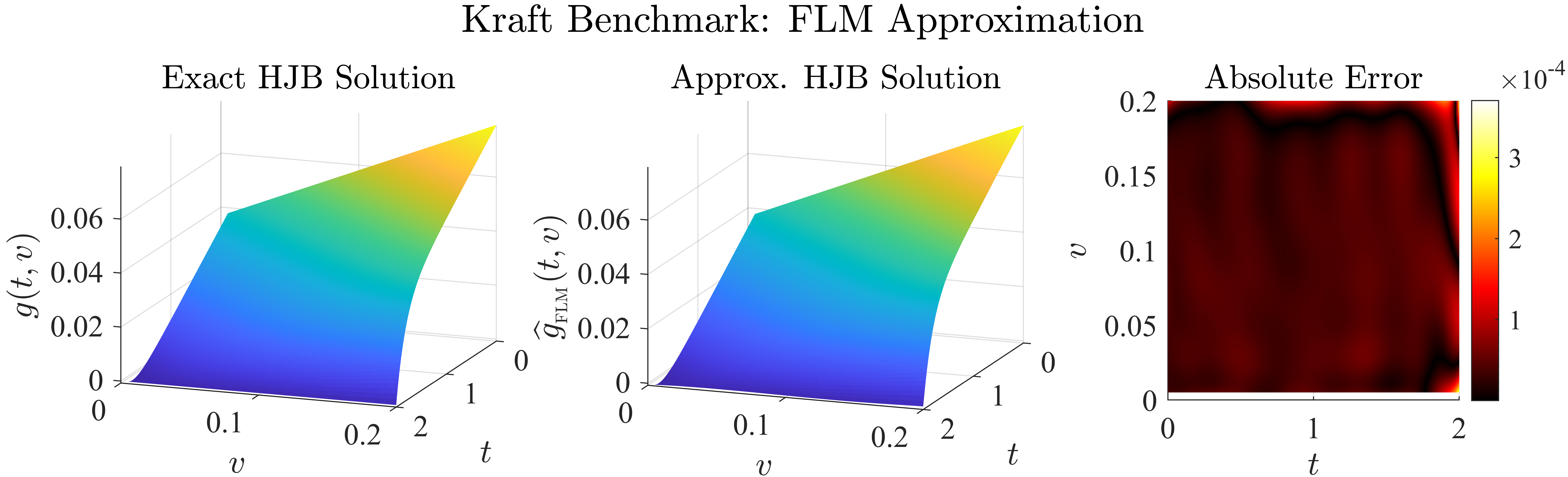}
        \caption{}
        \label{fig:Kraft_FLM_g}
    \end{subfigure}
    \vspace{0.15cm}

    \begin{subfigure}{0.90\linewidth}
        \centering
        \includegraphics[width=\linewidth]{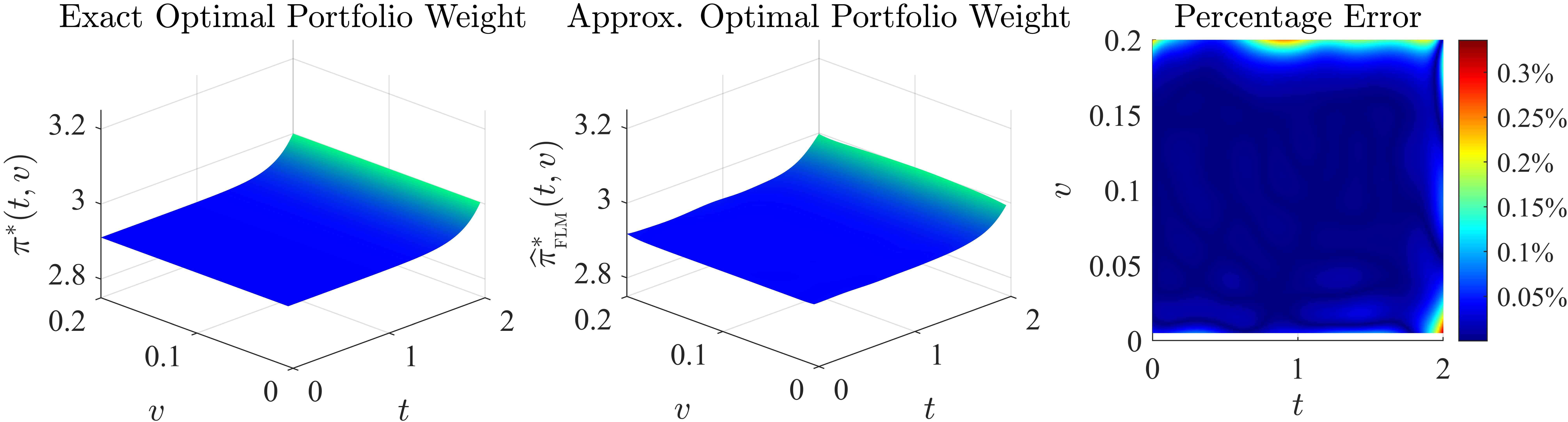}
        \caption{}
        \label{fig:Kraft_FLM_pi}
    \end{subfigure}

    \caption{Exact vs FLM approximation, Kraft benchmark: (a) reduced log-value function and (b) optimal portfolio weight.}
    \label{fig:Kraft_FLM_bench}
\end{figure}

The NNs are trained by minimizing the loss function in~\cref{eq:loss} with the residual in~\cref{eq:residual_bench} and coefficients in~\cref{eq:kraft_coeffs}, specific to this benchmark. To determine the accuracy of the trained NNs, we compute five standard error metrics in the test set: mean squared error (MSE), mean absolute error (MAE), maximum pointwise absolute error (Max Error), mean absolute percentage error (MAPE), and maximum pointwise percentage error (Max$\%$). Table~\ref{tab:kraft_errors} reports the MSE, MAE, and Max Error between the exact solution $g$ and its NN approximation $\widehat{g}$, together with the MSE, MAPE, and Max$\%$ between the exact optimal control and the control recovered from $\widehat{g}$. Both architectures reproduce the exact solution accurately, confirming that the training procedure recovers the known solution of the reduced HJB equation of this benchmark. Figures~\ref{fig:Kraft_MLP_bench}--\ref{fig:Kraft_FLM_bench} compare the exact and approximated $g$ and $\pi^{*}$, together with the pointwise error maps. Both NNs recover the optimal portfolio weight with a MAPE under $0.16\%$. The largest pointwise errors stay under $1.8\%$ and are confined to a relatively small region close to the edges of the domain.

\vspace{10pt}
\begin{table}[htbp]
\centering
\renewcommand{\arraystretch}{1.25}
\setlength{\tabcolsep}{1.9pt}
\begin{tabular}{ccccccccc}
\hline
$\gamma$ & Model & Network Size & $\text{MSE}_{\,\widehat{g}}$ & $\text{MAE}_{\,\widehat{g}}$ & $\text{Max Error}_{\,\widehat{g}}$
      & $\text{MSE}_{\,\widehat{\pi}^{*}}$ & $\text{MAPE}_{\,\widehat{\pi}^{*}}$ & $\text{Max \%}_{\,\widehat{\pi}^{*}}$\\
\hline
\multirow{6}{*}{$0.5$}
    & \multirow{3}{*}{MLP} & $(15, 15)$ & $2.04 \times 10^{-6}$ & $1.25 \times 10^{-3}$ & $5.00 \times 10^{-3}$
    & $4.78 \times 10^{-5}$ & $0.15\%$ & $1.73\%$\\
    & & $(10, 10, 10)$ & $2.26 \times 10^{-6}$ & $1.32 \times 10^{-3}$ & $5.22 \times 10^{-3}$
    & $5.23 \times 10^{-5}$ & $0.16\%$ & $1.80\%$\\
    & & $(15, 15, 10)$ & $1.19 \times 10^{-6}$ & $8.97 \times 10^{-4}$ & $3.88 \times 10^{-3}$
    & $3.25 \times 10^{-5}$ & $0.12\%$ & $1.52\%$\\
\cline{2-9}
    & \multirow{3}{*}{FLM} & $36$ & $1.92 \times 10^{-8}$ & $1.16 \times 10^{-4}$ & $1.23 \times 10^{-3}$
    & $2.73 \times 10^{-6}$ & $0.02\%$ & $0.87\%$\\
    & & $49$ & $1.49 \times 10^{-8}$ & $1.04 \times 10^{-4}$ & $1.02 \times 10^{-3}$
    & $2.62 \times 10^{-6}$ & $0.02\%$ & $0.72\%$\\
    & & $64$ & $1.08 \times 10^{-8}$ & $9.32 \times 10^{-5}$ & $8.15 \times 10^{-4}$
    & $2.53 \times 10^{-6}$ & $0.02\%$ & $0.67\%$\\
\hline
\multirow{6}{*}{$2$}
    & \multirow{3}{*}{MLP} & $(15, 15)$ & $5.69 \times 10^{-7}$ & $6.55 \times 10^{-4}$ & $2.80 \times 10^{-3}$
    & $9.90 \times 10^{-7}$ & $0.09\%$ & $1.00\%$\\
    & & $(10, 10, 10)$ & $6.99 \times 10^{-7}$ & $7.21 \times 10^{-4}$ & $2.98 \times 10^{-3}$
    & $1.22 \times 10^{-6}$ & $0.10\%$ & $1.03\%$\\
    & & $(15, 15, 10)$ & $4.84 \times 10^{-7}$ & $5.62 \times 10^{-4}$ & $2.50 \times 10^{-3}$
    & $8.53 \times 10^{-7}$ & $0.08\%$ & $0.94\%$\\
\cline{2-9}
    & \multirow{3}{*}{FLM} & $36$ & $3.53 \times 10^{-9}$ & $5.07 \times 10^{-5}$ & $4.89 \times 10^{-4}$
    & $3.99 \times 10^{-8}$ & $0.01\%$ & $0.36\%$\\
    & & $49$ & $1.27 \times 10^{-9}$ & $2.99 \times 10^{-5}$ & $3.43 \times 10^{-4}$
    & $3.06 \times 10^{-8}$ & $0.01\%$ & $0.25\%$\\
    & & $64$ & $2.47 \times 10^{-9}$ & $4.37 \times 10^{-5}$ & $3.16 \times 10^{-4}$
    & $4.26 \times 10^{-8}$ & $0.01\%$ & $0.30\%$\\
\hline
\end{tabular}
\caption{Approximation errors on the Kraft benchmark for different network sizes and two risk-aversion levels ($\gamma = 0.5$ and $\gamma = 2$). All reported errors are averaged over ten training runs.}
\label{tab:kraft_errors}
\end{table}

%--------------Kraft benchmark Figures-------------
 
\subsection{Boguslavskaya--Muravey benchmark}  
\label{sec:bm_bench}
The optimal investment problem solved in closed form by \citet{BM2016} is the second special
case of the Merton--Heston problem: the risk premium is held constant and consumption is again
absent. Unlike the Kraft benchmark, a constant premium makes the HJB solution non-affine in
$v$. The purpose of this benchmark is therefore to confirm that the NNs recover the exact 
constant-premium solution. We choose $\mu-r = 0.06$ and set $r = 0$ following \citet{BM2016}, and remove consumption so that
$\ustar\equiv 0$. Its exact solution, expressed through Whittaker functions, is derived in~\ref{app:bm}.

% The NNs are trained by minimizing the loss function~\cref{eq:loss}, adapted to these changes, with residual and terminal weights $(\lambda_{r},\lambda_{T})=(15,1)$ for the FLM and $(\lambda_{r},\lambda_{T})=(1,2)$ for the MLP, and an initial learning rate of $10^{-4}$ for the FLM and $10^{-3}$ for the MLP.

\begin{figure}[htbp]
    \centering
    \begin{subfigure}{0.90\linewidth}
        \centering
        \includegraphics[width=\linewidth]{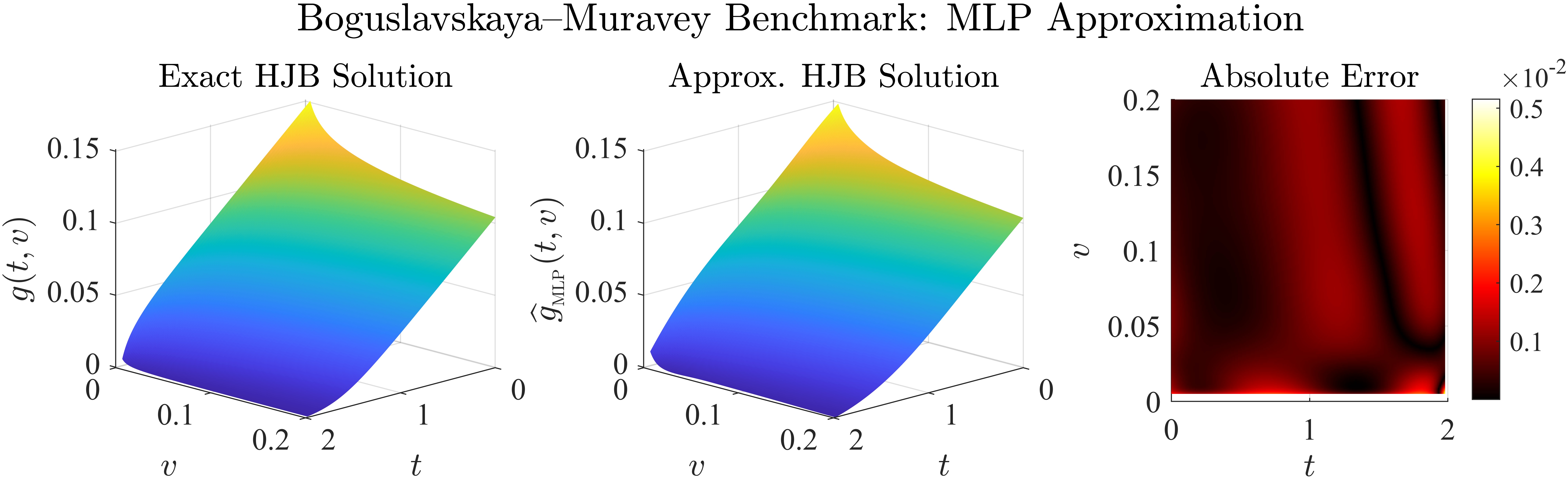}
        \caption{}
        \label{fig:BM_MLP_g}
    \end{subfigure}
    \vspace{0.15cm}

    \begin{subfigure}{0.90\linewidth}
        \centering
        \includegraphics[width=\linewidth]{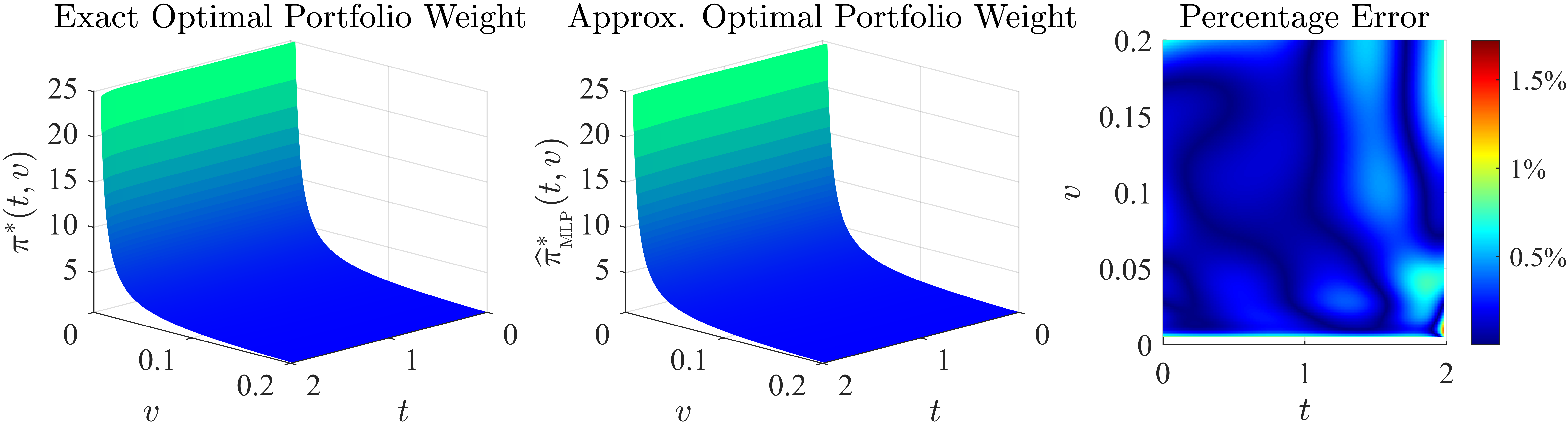}
        \caption{}
        \label{fig:BM_MLP_pi}
    \end{subfigure}

    \caption{Exact vs MLP approximation, Boguslavskaya--Muravey benchmark: (a) reduced log-value function and (b) optimal portfolio weight.}
    \label{fig:BM_MLP_bench}
\end{figure}

\begin{figure}[htbp]
    \centering
    \begin{subfigure}{0.90\linewidth}
        \centering
        \includegraphics[width=\linewidth]{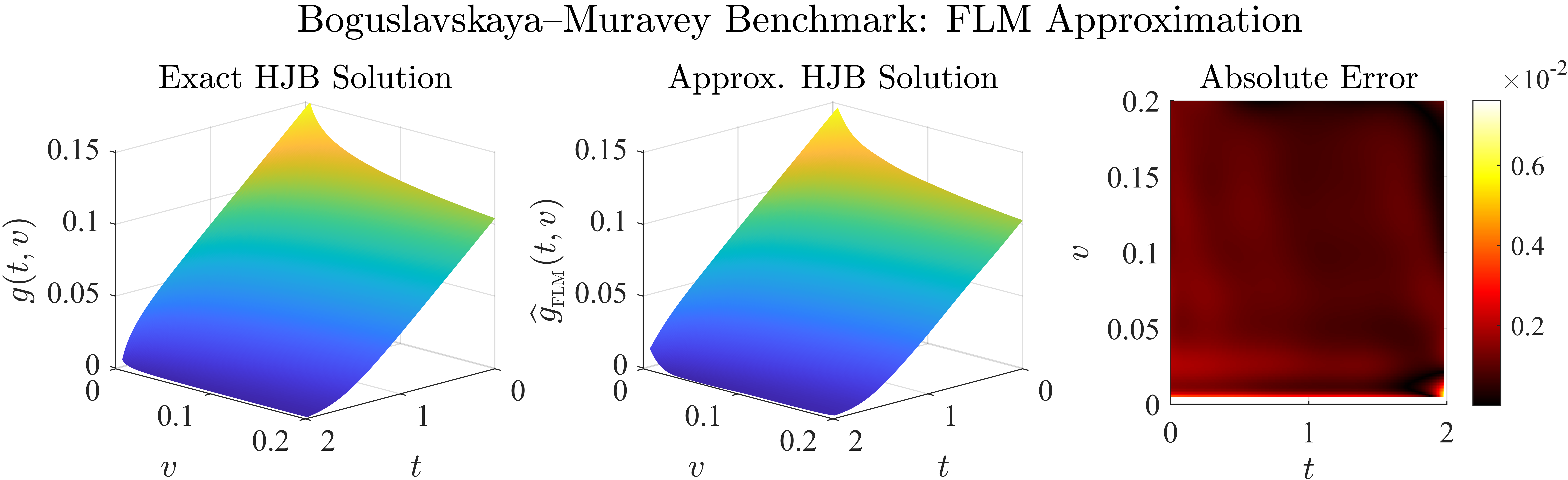}
        \caption{}
        \label{fig:BM_FLM_g}
    \end{subfigure}
    \vspace{0.15cm}

    \begin{subfigure}{0.90\linewidth}
        \centering
        \includegraphics[width=\linewidth]{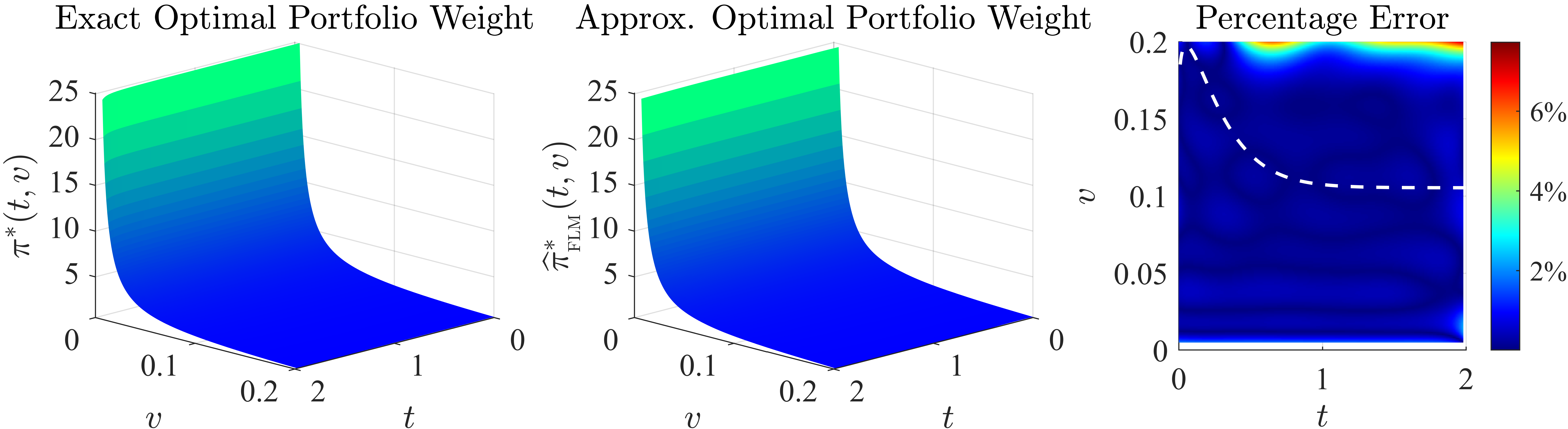}
        \caption{}
        \label{fig:BM_FLM_pi}
    \end{subfigure}

    \caption{Exact vs FLM approximation, Boguslavskaya--Muravey benchmark: (a) reduced log-value function and (b) optimal portfolio weight. The dashed curve in~(b) is the quantile envelope $Q(t,v_0^{\max};p)$.}
    \label{fig:BM_FLM_bench}
\end{figure}

The NNs are trained by minimizing the loss function in~\cref{eq:loss} with the residual in~\cref{eq:residual_bench} and coefficients in~\cref{eq:bm_coeffs}, specific to this benchmark. We report the same error metrics as in the Kraft benchmark. Table~\ref{tab:bm_errors} lists them for both architectures, and Figures~\ref{fig:BM_MLP_bench}--\ref{fig:BM_FLM_bench} compare the exact and approximated $g$ and $\pi^{*}$. The value function is reproduced by both NNs with an MAE of order $10^{-4}$--$10^{-3}$. MLP approximates the portfolio weight with MAPE below $0.2\%$ and $\text{Max\%}$ below $2\%$. FLM approximates it with MAPE up to about $1.1\%$ and $\text{Max\%}$ up to about $25\%$, depending on the network size. These large values of $\text{Max\%}$ are localized artifacts, not representative measures of accuracy. They sit very close to the $v_{\max}$ boundary, above the quantile envelope $Q(t,v_0^{\max};p)$, where the variance process reaches with almost zero probability (see Figure~\ref{fig:cir_density}). Also, the optimal portfolio weight being very small on that region, a small absolute error shows up as a large percentage error. Both NNs reproduce the exact solution across the region of our practical interest. 

\vspace{10pt}
\begin{table}[htbp]
\centering
\renewcommand{\arraystretch}{1.25}
\setlength{\tabcolsep}{1.9pt}
\begin{tabular}{ccccccccc}
\hline
$\gamma$ & Model & Network Size & $\text{MSE}_{\,\widehat{g}}$ & $\text{MAE}_{\,\widehat{g}}$ & $\text{Max Error}_{\,\widehat{g}}$
      & $\text{MSE}_{\,\widehat{\pi}^{*}}$ & $\text{MAPE}_{\,\widehat{\pi}^{*}}$ & $\text{Max \%}_{\,\widehat{\pi}^{*}}$\\
\hline
\multirow{6}{*}{$0.5$}
    & \multirow{3}{*}{MLP} & $(15, 15)$ & $7.62 \times 10^{-7}$ & $7.65 \times 10^{-4}$ & $5.99 \times 10^{-3}$
    & $3.97 \times 10^{-4}$ & $0.19\%$ & $1.90\%$\\
    & & $(10, 10, 10)$ & $6.17 \times 10^{-7}$ & $6.42 \times 10^{-4}$ & $4.61 \times 10^{-3}$
    & $2.87 \times 10^{-4}$ & $0.17\%$ & $1.64\%$\\
    & & $(15, 15, 10)$ & $4.76 \times 10^{-7}$ & $6.18 \times 10^{-4}$ & $4.80 \times 10^{-3}$
    & $3.03 \times 10^{-4}$ & $0.15\%$ & $1.76\%$\\
\cline{2-9}
    & \multirow{3}{*}{FLM} & $36$ & $1.45 \times 10^{-6}$ & $1.09 \times 10^{-3}$ & $6.97 \times 10^{-3}$
    & $1.48 \times 10^{-3}$ & $0.38\%$ & $7.40\%$\\
    & & $49$ & $1.88 \times 10^{-6}$ & $1.26 \times 10^{-3}$ & $5.73 \times 10^{-3}$
    & $1.29 \times 10^{-3}$ & $0.50\%$ & $12.10\%$\\
    & & $64$ & $1.17 \times 10^{-6}$ & $9.69 \times 10^{-4}$ & $4.45 \times 10^{-3}$
    & $1.46 \times 10^{-3}$ & $1.12\%$ & $24.89\%$\\
\hline
\multirow{6}{*}{$2$}
    & \multirow{3}{*}{MLP} & $(15, 15)$ & $1.59 \times 10^{-7}$ & $3.53 \times 10^{-4}$ & $2.92 \times 10^{-3}$
    & $4.31 \times 10^{-6}$ & $0.09\%$ & $0.92\%$\\
    & & $(10, 10, 10)$ & $2.08 \times 10^{-7}$ & $3.97 \times 10^{-4}$ & $2.57 \times 10^{-3}$
    & $4.28 \times 10^{-6}$ & $0.12\%$ & $0.87\%$\\
    & & $(15, 15, 10)$ & $1.38 \times 10^{-7}$ & $3.32 \times 10^{-4}$ & $2.40 \times 10^{-3}$
    & $3.49 \times 10^{-6}$ & $0.09\%$ & $0.85\%$\\
\cline{2-9}
    & \multirow{3}{*}{FLM} & $36$ & $3.32 \times 10^{-7}$ & $5.25 \times 10^{-4}$ & $3.15 \times 10^{-3}$
    & $1.58 \times 10^{-5}$ & $0.23\%$ & $4.35\%$\\
    & & $49$ & $4.10 \times 10^{-7}$ & $5.92 \times 10^{-4}$ & $2.76 \times 10^{-3}$
    & $1.35 \times 10^{-5}$ & $0.28\%$ & $6.53\%$\\
    & & $64$ & $2.04 \times 10^{-7}$ & $3.86 \times 10^{-4}$ & $2.11 \times 10^{-3}$
    & $1.74 \times 10^{-5}$ & $0.61\%$ & $13.39\%$\\
\hline
\end{tabular}
\caption{Approximation errors on the Boguslavskaya--Muravey benchmark for different network sizes and two risk-aversion levels ($\gamma = 0.5$ and $\gamma = 2$). All reported errors are averaged over ten training runs.}
\label{tab:bm_errors}
\end{table}

%--------------BM benchmark Figures-------------

\subsection{General problem}
\label{sec:general_numerical}
\begin{figure}[htbp]
    \centering
    %-------------- (a)
    \begin{subfigure}{0.90\linewidth}
        \centering
        \includegraphics[width=\linewidth]{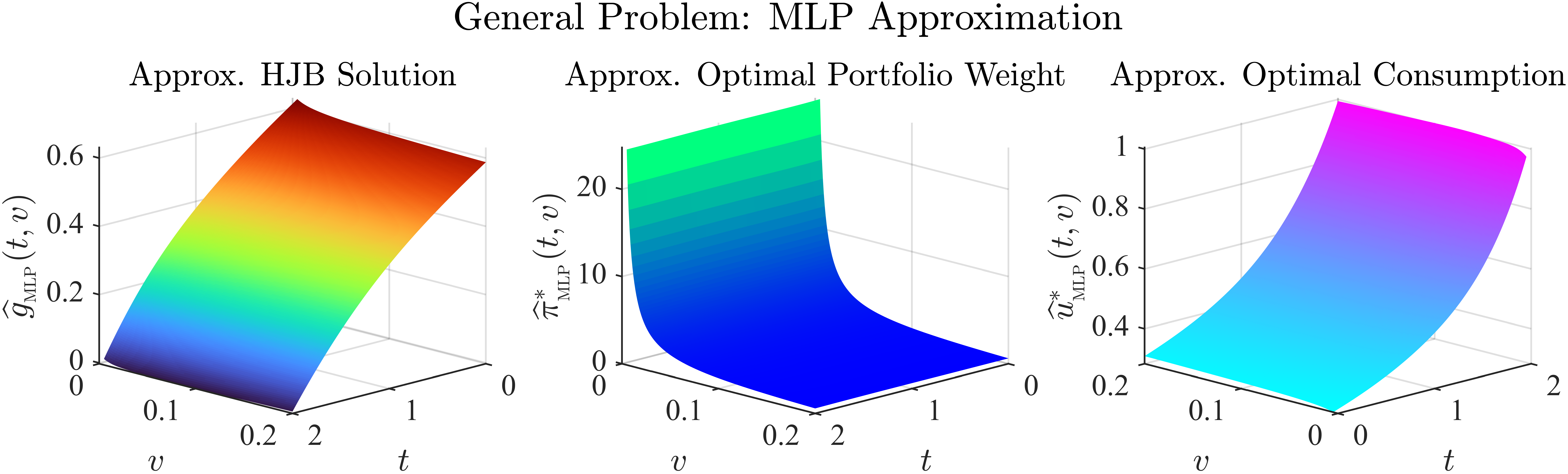}
        \caption{}
        \label{fig:General_MLP}
    \end{subfigure}

    \vspace{0.15cm}
    
    %-------------- (b)
    \begin{subfigure}{0.90\linewidth}
        \centering
        \includegraphics[width=\linewidth]{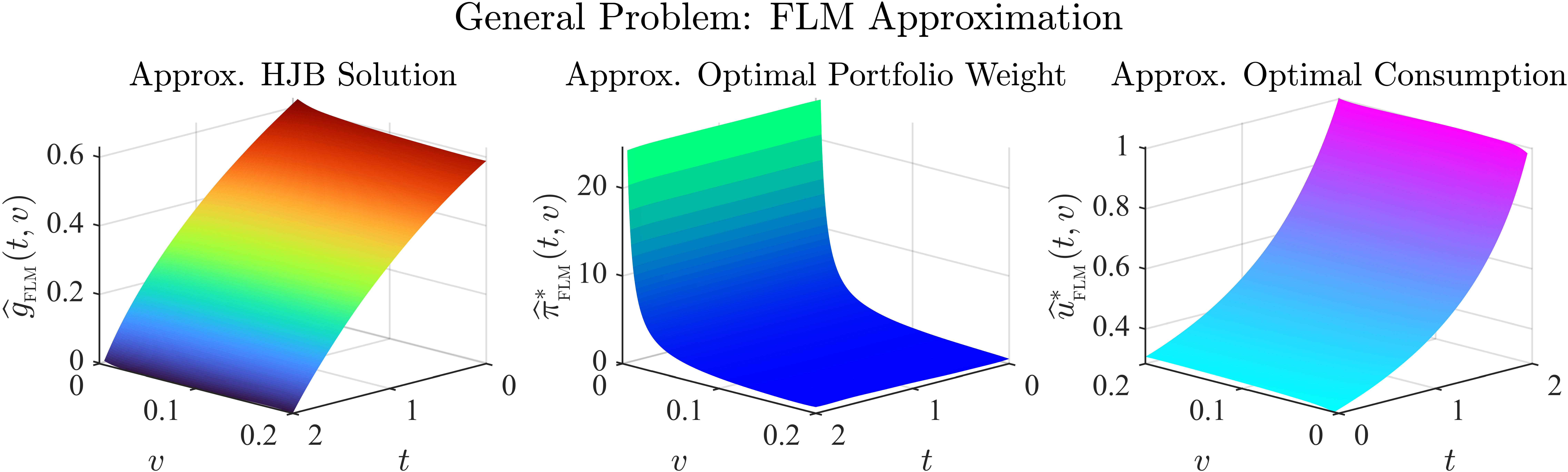}
        \caption{}
        \label{fig:General_FLM}
    \end{subfigure}
    
    \caption{(a) MLP and (b) FLM approximations of the reduced log-value function, and the recovered optimal portfolio weight and the optimal consumption--wealth ratio.}
    \label{fig:general_fig}
\end{figure}

The two previous benchmarks in Sections~\ref{sec:kraft_bench} and~\ref{sec:bm_bench} were chosen because a closed-form solution can be written for each, therefore allowing us to test the two
NN architectures against exact solutions. Now, we solve the general problem, in which the risk premium is constant and the investor
consumes throughout the time horizon $[0,T]$, which admits no known closed-form solution. As a consequence, the affine and integral-transform constructions used for the benchmarks no longer apply in this case. 
% Both NNs are trained on the full loss~\cref{eq:loss} with an initial learning rate of $10^{-3}$ for MLP and $10^{-4}$ for FLM. 
To approximate the solution of this general problem, an MLP and an FLM are trained on the full loss in~\cref{eq:loss}. Figures~\ref{fig:General_MLP} and~\ref{fig:General_FLM} show the MLP and FLM approximations of the value function $\widehat{g}$, together with the corresponding optimal portfolio weight $\widehat{\pi}^{*}$ and the optimal consumption--wealth ratio $\widehat{u}^{*}$. As required by the terminal condition in~\cref{eq:termG}, $\widehat{g}(T,v) \approx 0$, and the surface $\widehat{g}$ decreases as $t$ increases, since a shorter remaining horizon carries less consumption utility. The consumption ratio approaches $1$ near $t=T$, matching $\widehat{u}^{*}=e^{-\widehat{g}/\gamma}$ and the terminal condition in~\cref{eq:termG}.

%--------------General problem figures-------------

\begin{figure}[htbp]
    \centering
    \includegraphics[width=0.75\linewidth]{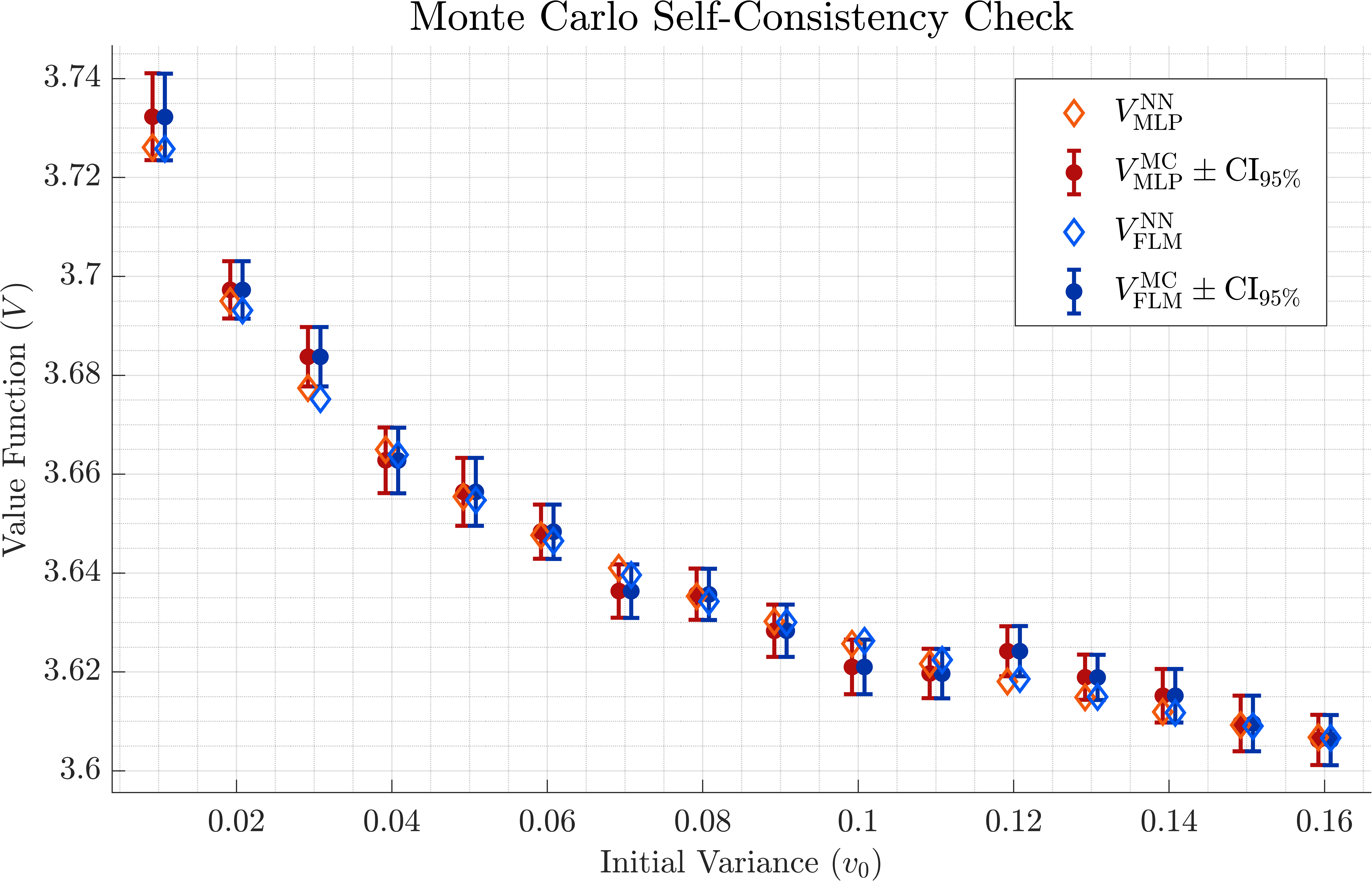}
    \caption{Self-consistency check: reported $V^{\mathrm{NN}}$ (markers) versus
        simulated $V^{\mathrm{MC}}$ with $95\%$ confidence intervals (error bars).}
    \label{fig:MC}
\end{figure}

Given the lack of an exact solution for the general problem, we compare the approximations obtained via a self-consistency check, doing so by replicating, via simulation, both wealth and variance forward in time under the actuation of the approximate optimal controls. As such, we estimate the value function by computing \cref{eq:objective} for several trajectories departing from the range of allowable initial conditions and compare it with the approximated value function. We start each path from $t=0$ and fix $x_0=1$ without loss of generality. For each initial variance $v_0$ we compare the reported value $V^{\mathrm{NN}}=\tfrac{1}{1-\gamma}e^{\widehat{g}(0,v_0)}$ with the Monte Carlo estimate $V^{\mathrm{MC}}$ of
$\mathbb{E}\!\big[\int_0^T e^{-\delta s}U(c_s)\,ds+e^{-\delta T}U(x_T)\big]$. The wealth and variance follow the controlled system dynamics in~\cref{eq:wealth,eq:var} under an Euler scheme with $M=2000$ steps, using correlated Brownian increments. In the rare case of $v$ going
outside $[v_{\min},v_{\max}]$, the control inputs are held at the nearest boundary. Each estimate uses $100{,}000$ antithetic paths (a variance-reduction technique that pairs each path with one driven by the negated Brownian increments \citep{G2004}), with each antithetic pair treated as one independent observation. The $95\%$ confidence interval $V^{\mathrm{MC}}\pm\text{CI}_{95\%}$ is obtained by batching the antithetic pairs into $B=50$ groups. Figure~\ref{fig:MC} plots $V^{\mathrm{NN}}$ against $V^{\mathrm{MC}}\pm\text{CI}_{95\%}$ over $v_0\in[0.01,0.16]$, with the 
numerical values tabulated in Table~\ref{tab:general_mc} of~\ref{app:sensitivity}. The absolute relative error $|\varepsilon_{\mathrm{rel}}|=|V^{\mathrm{NN}}-V^{\mathrm{MC}}|/|V^{\mathrm{MC}}|$ between $V^{\mathrm{NN}}$ and $V^{\mathrm{MC}}$ is below $0.23\%$, both
NNs are therefore self-consistent. In addition, we compare the solutions approximated by both NNs with an independent solution of the general problem solved by a Crank--Nicolson finite-difference (FD) method. The NN-based and the FD solutions agree closely (Table~\ref{tab:general_fd} in~\ref{app:fd}), which further supports the feasibility of the NN approximation. The robustness of these results to changes in the model parameters is briefly tested in~\ref{app:sensitivity}.

\begin{figure}[htbp]
    \centering
    \includegraphics[width=0.9\linewidth]{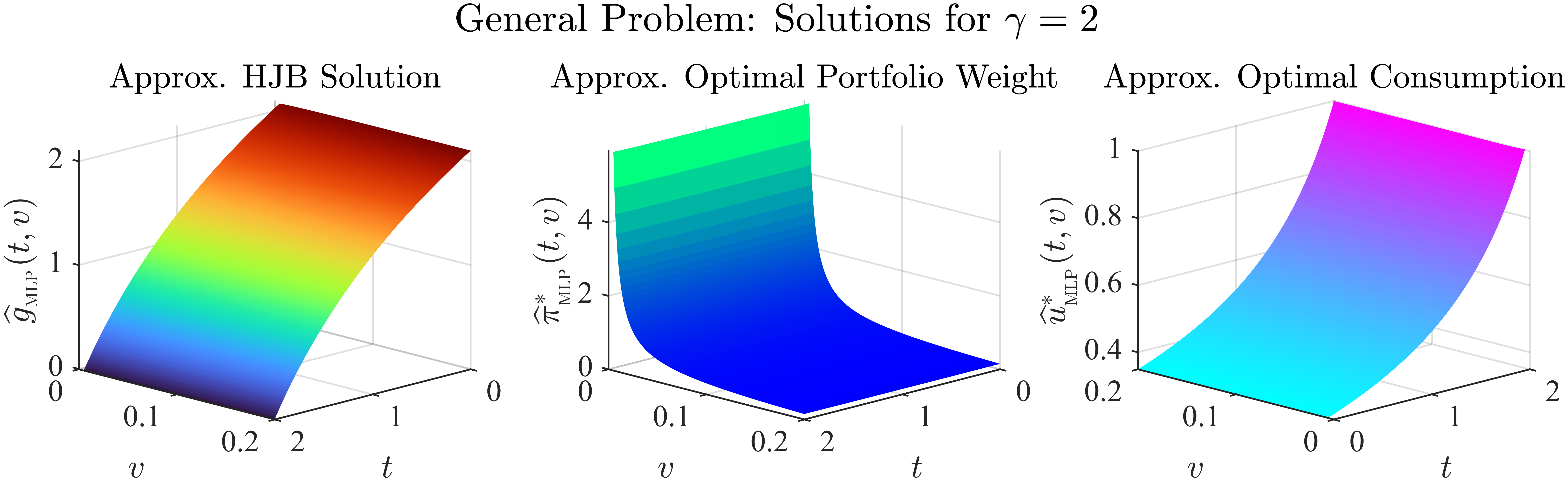}
    \caption{Solutions to the general problem for $\gamma = 2$. Only the MLP approximation is shown since FLM also produces similar surfaces.}
    \label{fig:general_solution_gamma_2}
\end{figure}

\begin{figure}[htbp]
    \centering
    \begin{subfigure}{0.9\linewidth}
        \centering
        \includegraphics[width=\linewidth]{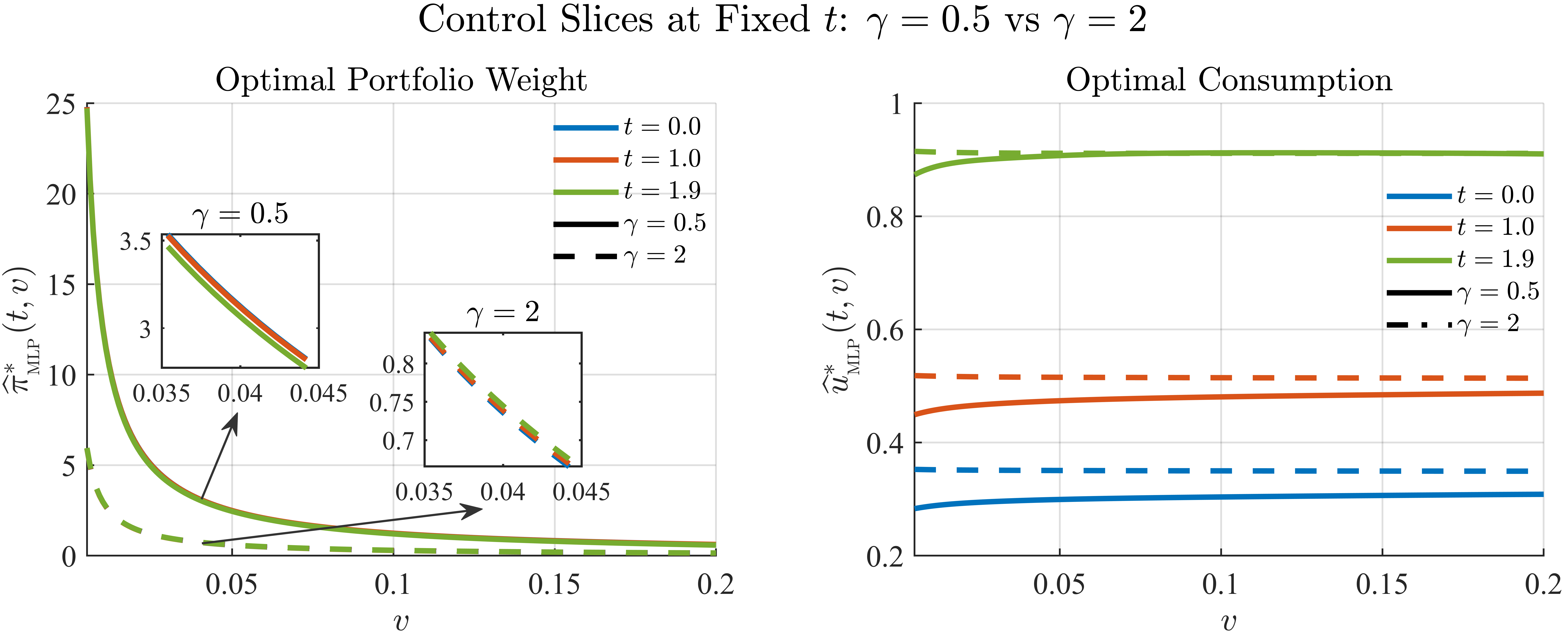}
        \caption{}
        \label{fig:slices_fixed_t}
    \end{subfigure}
    \vspace{0.2cm}

    \begin{subfigure}{0.9\linewidth}
        \centering
        \includegraphics[width=\linewidth]{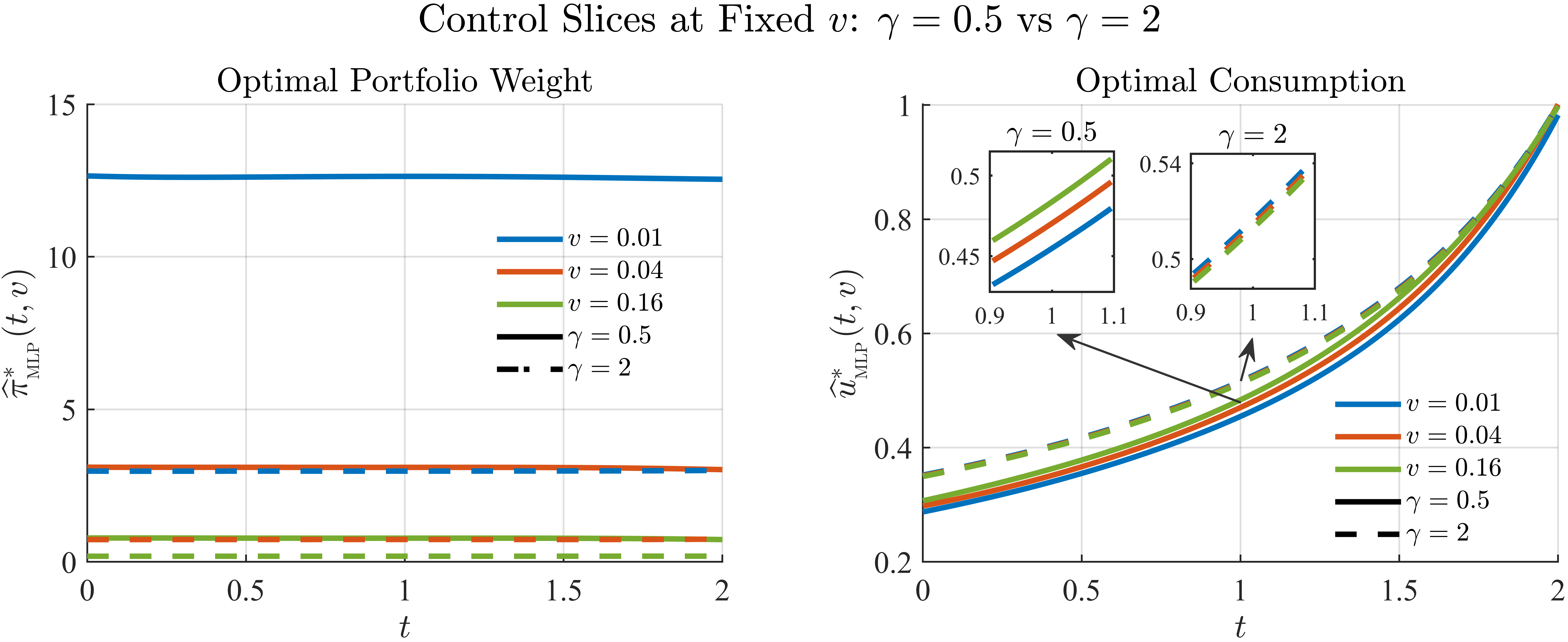}
        \caption{}
        \label{fig:slices_fixed_v}
    \end{subfigure}

    \caption{Control slices at (a) fixed $t$ ($t\in\{0,1,1.9\}$) (b) fixed $v$ ($v\in\{0.01,0.04,0.16\}$), for $\gamma=0.5$ (solid) and $\gamma=2$ (dashed): optimal portfolio weight (left) and consumption--wealth ratio (right).}
    \label{fig:slices}
\end{figure}

In the Kraft benchmark, the risk premium is proportional to the variance, so its optimal portfolio $\pi^{*}$ is flat in $v$, staying between $2.91$ and $3.00$ over the time horizon $[0, T]$. In the general problem, however, the portfolio weight is directly affected by the level of volatility. The investor holds a large position in the
risky asset when volatility is low and reduces it as volatility rises. The weight $\widehat{\pi}^{*}$ varies from about $25$ near $v_{\min}$, to $3$ at the long-run variance $v=\theta$, down to below one near $v_{\max}$. Since the Boguslavskaya--Muravey benchmark has the same constant risk premium as the general problem, their portfolio weights have a similar shape. Figure~\ref{fig:general_solution_gamma_2} shows the solution surfaces for $\gamma=2$, 
and Figure~\ref{fig:slices} compares 
the two controls at $\gamma=0.5$ and $\gamma=2$. At both risk-aversion levels, the portfolio weight changes little over time, and a more risk-averse investor ($\gamma=2$) holds a smaller position. 
The consumption--wealth ratio $\widehat{u}^{*}=e^{-\widehat{g}/\gamma}$ rises from about $0.29$ at $t=0$ to one at $t=T$. Its sensitivity to volatility depends on the risk-aversion level. At $\gamma=0.5$ it increases with $v$, so the investor takes more risk  and consumes less in calm markets, and takes less risk and consumes more in volatile ones, while at $\gamma=2$ it stays nearly flat in $v$. 
The more risk-averse investor thus adjusts consumption far less as volatility changes. This de-risking in volatile markets is the behavior that motivated the constant-premium model in Section~\ref{sec:Introduction}.

\section{Conclusions and future work}
\label{sec:conclusion}
We proposed a neural network-based solution to Merton's consumption-investment problem with Heston stochastic volatility, assuming a constant risk premium for which no closed-form or numerical solution currently exists in the portfolio optimization literature. The NNs are trained on a finite rectangular domain without any boundary conditions, yet a single trained NN produces a solution valid across a range of initial states rather than at a fixed one. On the two benchmark problems, solved analytically by \citet{K2005} and \citet{BM2016}, both MLP and FLM recover the ground truth over the region that the variance process actually reaches. On the general problem, where no closed-form solution exists, the value function approximated by each NN agrees with the Monte Carlo estimate of the realized objective functional with a relative error much smaller than $1\%$, confirming that both are self-consistent. The approximated controls also reproduce the economic behavior expected from an investor when the risk premium is constant. At both risk-aversion levels, the investor takes less risk as volatility rises, and holds a position that stays almost constant over time. While a less risk-averse investor consumes more as volatility rises, a more risk-averse investor adjusts consumption far less as volatility changes.

The same boundary condition-free, initial condition-dependent NN-based method can be applied to the Merton--Heston problem with multiple risky assets or multivariate stochastic volatility. In such cases, grid-based methods such as FD suffer from the curse of dimensionality as the number of state variables grows, whereas mesh-free NN-based solvers remain computationally tractable. Portfolio constraints such as short-selling or borrowing limits, or bounds on the consumption rate can also be incorporated. Our NN training relies on the optimal controls being available in closed form in terms of the value function, which lets us remove the supremum in the HJB analytically. Problems where the Hamiltonian maximization has no such closed-form solution would instead require an actor--critic method, similar to the method proposed in \citet{CHJS2026}, that uses NN surrogates to learn the controls alongside the value function, which we leave for the future. 

% ════════════════════════════════════════════════════

\section*{Disclosure of interest}
The authors report no competing interests.

\section*{Data availability statement}
Data sharing is not applicable to this article as no new data were created or analyzed in this study. 

\section*{Funding}
No funding was received for conducting this study.

% BIBLIOGRAPHY
\renewcommand*{\bibfont}{\small} 
\printbibliography

@article{RMN2025,
title={Fourier Learning Machines: Nonharmonic Fourier-Based Neural Networks for Scientific Machine Learning},
author={Mominul Rubel and Adam Meyers and Gabriel Nicolosi},
journal={Transactions on Machine Learning Research},
issn={2835-8856},
year={2025},
url={https://openreview.net/forum?id=LPKt5vd7yz},
note={}
}

@article{RN2025,
  title={An Initial Condition-Dependent Neural Network Approach for Optimal Control Problems},
  author={Rubel, Mominul and Nicolosi, Gabriel},
  journal={Proceedings of the IISE Annual Conference \& Expo 2025},
  year={2025}
}

@article{NFG2022,
  title={Approximation of optimal control surfaces for 2$\times$ 2 skew-symmetric evolutionary game dynamics},
  author={Nicolosi, Gabriel and Friesz, Terry and Griffin, Christopher},
  journal={Chaos, Solitons \& Fractals},
  volume={163},
  pages={112535},
  year={2022},
  publisher={Elsevier}
}

@article{NG2023,
  title={Approximation of optimal control surfaces for the bass model with stochastic dynamics},
  author={Nicolosi, Gabriel and Griffin, Christopher},
  journal={Proceedings of the IISE Annual Conference \& Expo 2023},
  year={2023}
}

@article{NFG2025,
  title={Approximations and bounds for optimal controls via finite Fourier series},
  author={Nicolosi, Gabriel and Friesz, Terry and Griffin, Christopher},
  journal={Physica Scripta},
  volume={100},
  number={4},
  pages={045201},
  year={2025},
  publisher={IOP Publishing}
}

@article{RPK2019,
  title={Physics-informed neural networks: A deep learning framework for solving forward and inverse problems involving nonlinear partial differential equations},
  author={Raissi, Maziar and Perdikaris, Paris and Karniadakis, George E},
  journal={Journal of Computational physics},
  volume={378},
  pages={686--707},
  year={2019},
  publisher={Elsevier}
}

@article{M1969,
  title={Lifetime portfolio selection under uncertainty: The continuous-time case},
  author={Merton, Robert C},
  journal={The review of Economics and Statistics},
  pages={247--257},
  year={1969},
  publisher={JSTOR}
}

@article{M1971,
  title={Optimum consumption and portfolio rules in a continuous-time model},
  author={Merton, Robert C},
  journal={Journal of Economic Theory},
  volume={3},
  number={4},
  pages={373--413},
  year={1971},
  publisher={Elsevier}
}

@article{M1980,
  title={On estimating the expected return on the market: An exploratory investigation},
  author={Merton, Robert C},
  journal={Journal of financial economics},
  volume={8},
  number={4},
  pages={323--361},
  year={1980},
  publisher={Elsevier}
}

@article{MM2017,
  title={Volatility-managed portfolios},
  author={Moreira, Alan and Muir, Tyler},
  journal={The Journal of Finance},
  volume={72},
  number={4},
  pages={1611--1644},
  year={2017},
  publisher={Wiley Online Library}
}

@article{H1993,
  title={A closed-form solution for options with stochastic volatility with applications to bond and currency options},
  author={Heston, Steven L},
  journal={The review of financial studies},
  volume={6},
  number={2},
  pages={327--343},
  year={1993},
  publisher={Oxford University Press}
}

@article{CIR1985,
  title={A theory of the term structure of interest rates},
  author={Cox, John C and Ingersoll, Jonathan E and Ross, Stephen A and others},
  journal={Econometrica},
  volume={53},
  number={2},
  pages={385--407},
  year={1985},
  publisher={World Scientific}
}

@article{F1951,
  title={Two singular diffusion problems},
  author={Feller, William},
  journal={Annals of mathematics},
  volume={54},
  number={1},
  pages={173--182},
  year={1951},
  publisher={JSTOR}
}

@article{AK2007,
  title={Maximum likelihood estimation of stochastic volatility models},
  author={Aït-Sahalia, Yacine and Kimmel, Robert},
  journal={Journal of financial economics},
  volume={83},
  number={2},
  pages={413--452},
  year={2007},
  publisher={Elsevier}
}

@article{KO1996,
  title={Dynamic nonmyopic portfolio behavior},
  author={Kim, Tong Suk and Omberg, Edward},
  journal={The Review of Financial Studies},
  volume={9},
  number={1},
  pages={141--161},
  year={1996},
  publisher={Oxford University Press}
}

@article{ChV2005,
  title={Dynamic consumption and portfolio choice with stochastic volatility in incomplete markets},
  author={Chacko, George and Viceira, Luis M},
  journal={The Review of Financial Studies},
  volume={18},
  number={4},
  pages={1369--1402},
  year={2005},
  publisher={Oxford University Press}
}

@article{SCM2017,
  title={An explicit solution for a portfolio selection problem with stochastic volatility},
  author={Sandjo, Albert Nana and Colin, Fabrice and Moutari, Salissou},
  journal={Journal of Mathematical Finance},
  volume={7},
  pages={199--218},
  year={2017}
}

@article{BM2016,
  title={An explicit solution for optimal investment in Heston model},
  author={Boguslavskaya, Elena and Muravey, Dmitry},
  journal={Theory of Probability \& Its Applications},
  volume={60},
  number={4},
  pages={679--688},
  year={2016},
  publisher={SIAM}
}

@article{KP2024,
  title={Portfolio optimization with feedback strategies based on artificial neural networks},
  author={Kopeliovich, Yaacov and Pokojovy, Michael},
  journal={Finance Research Letters},
  volume={69},
  pages={106185},
  year={2024},
  publisher={Elsevier}
}

@article{K2005,
  title={Optimal portfolios and Heston's stochastic volatility model: an explicit solution for power utility},
  author={Kraft, Holger},
  journal={Quantitative Finance},
  volume={5},
  number={3},
  pages={303--313},
  year={2005},
  publisher={Taylor \& Francis}
}

@article{L2007,
  title={Portfolio selection in stochastic environments},
  author={Liu, Jun},
  journal={The Review of Financial Studies},
  volume={20},
  number={1},
  pages={1--39},
  year={2007},
  publisher={Oxford University Press}
}

@article{WCF2017,
  title={Optimal consumption and portfolio decision with Heston’s SV model under HARA utility criterion},
  author={Wang, Chunfeng and Chang, Hao and Fang, Zhenming},
  journal={Journal of Systems Science and Information},
  volume={5},
  number={1},
  pages={21--33},
  year={2017},
  publisher={De Gruyter}
}

@article{ZT2013,
  title={A stochastic volatility model and optimal portfolio selection},
  author={Zeng, Xudong and Taksar, Michael},
  journal={Quantitative Finance},
  volume={13},
  number={10},
  pages={1547--1558},
  year={2013},
  publisher={Taylor \& Francis}
}

@article{BL2013,
  title={Optimal portfolios for financial markets with Wishart volatility},
  author={B{\"a}uerle, Nicole and Li, Zejing},
  journal={Journal of Applied Probability},
  volume={50},
  number={4},
  pages={1025--1043},
  year={2013},
  publisher={Cambridge University Press}
}

@article{ZG2016,
  title={Optimal strategies for asset allocation and consumption under stochastic volatility},
  author={Zhang, Qiang and Ge, Lei},
  journal={Applied Mathematics Letters},
  volume={58},
  pages={69--73},
  year={2016},
  publisher={Elsevier}
}

@article{GZ2020,
  title={Numerical Solutions to Optimal Portfolio Selection and Consumption Strategies under Stochastic Volatility},
  author={Ge, Lei and Zhang, Qiang},
  journal={Complexity},
  volume={2020},
  number={1},
  pages={9548060},
  year={2020},
  publisher={Wiley Online Library}
}

@article{CG2021,
  title={A learning-based strategy for portfolio selection},
  author={Chen, Shun and Ge, Lei},
  journal={International Review of Economics \& Finance},
  volume={71},
  pages={936--942},
  year={2021},
  publisher={Elsevier}
}

@article{MG2025,
  title={Dynamic Asset Allocation for Pension Funds: A Stochastic Control Approach Using the Heston Model},
  author={Marozva, Desmond and Gherghina, {\c{S}}tefan Cristian},
  journal={Journal of Risk and Financial Management},
  volume={18},
  number={11},
  pages={640},
  year={2025},
  publisher={MDPI}
}

@article{CNN2025,
  title={Continuous-time optimal investment with portfolio constraints: a reinforcement learning approach},
  author={Chau, Huy and Nguyen, Duy and Nguyen, Thai},
  journal={European Journal of Operational Research},
  year={2025},
  publisher={Elsevier}
}

@book{FS2006,
  title={Controlled Markov processes and viscosity solutions},
  author={Fleming, Wendell H and Soner, H Mete},
  year={2006},
  publisher={Springer}
}

@article{NGK2021,
  title={Adaptive deep learning for high-dimensional Hamilton--Jacobi--Bellman equations},
  author={Nakamura-Zimmerer, Tenavi and Gong, Qi and Kang, Wei},
  journal={SIAM Journal on Scientific Computing},
  volume={43},
  number={2},
  pages={A1221--A1247},
  year={2021},
  publisher={SIAM}
}

@article{HJ2017,
  title={Deep learning-based numerical methods for high-dimensional parabolic partial differential equations and backward stochastic differential equations},
  author={Han, Jiequn and Jentzen, Arnulf and others},
  journal={Communications in mathematics and statistics},
  volume={5},
  number={4},
  pages={349--380},
  year={2017},
  publisher={Springer}
}

@article{HJE2018,
  title={Solving high-dimensional partial differential equations using deep learning},
  author={Han, Jiequn and Jentzen, Arnulf and E, Weinan},
  journal={Proceedings of the National Academy of Sciences},
  volume={115},
  number={34},
  pages={8505--8510},
  year={2018},
  publisher={National Academy of Sciences}
}

@article{CHJS2026,
  title={Neural Actor-Critic Methods for Hamilton-Jacobi-Bellman PDEs: Asymptotic Analysis and Numerical Studies},
  author={Cohen, Samuel N and Hebner, Jackson and Jiang, Deqing and Sirignano, Justin},
  journal={arXiv preprint arXiv:2507.06428},
  year={2026}
}

@book{MWG1995,
  title={Microeconomic theory},
  author={Mas-Colell, Andreu and Whinston, Michael Dennis and Green, Jerry R and others},
  volume={1},
  year={1995},
  publisher={Oxford university press New York}
}

@article{WQW2026,
  title={Optimal portfolio choice with capital gains tax under Heston’s stochastic volatility model},
  author={Wang, Qi and Qian, Linyi and Wang, Wei},
  journal={JIMO},
  volume={22},
  number={3},
  pages={1419--1439},
  year={2026}
}

@article{RC2026,
  title={A Near Optimal Portfolio Rule for the Life Cycle Merton Problem: L. Reus, P. Casta{\~n}eda},
  author={Reus, Lorenzo and Casta{\~n}eda, Pablo},
  journal={Computational Economics},
  volume={67},
  number={1},
  pages={145--179},
  year={2026},
  publisher={Springer}
}

@article{S2021,
  title={Merton investment problems in finance and insurance for the hawkes-based models},
  author={Swishchuk, Anatoliy},
  journal={Risks},
  volume={9},
  number={6},
  pages={108},
  year={2021},
  publisher={MDPI}
}

@article{HJ2025,
  author  = {Huh, Jeonggyu and Jeong, Seungwon and Jeon, Jaegi},
  title   = {Pontryagin-guided Direct Policy Optimization for Continuous-Time Portfolio Problem},
  journal = {Journal of Industrial and Management Optimization},
  volume   = {21},
  pages    = {5687--5715},
  year     = {2025}
}

@article{G2026,
  title={On utility maximization under multivariate fake stationary affine volterra models},
  author={Gnabeyeu, Emmanuel},
  journal={arXiv preprint arXiv:2603.11046},
  year={2026}
}

@article{MP2025, 
  title={Portfolio time consistency and utility weighted discount rates},
  author={Mbodji, Oumar and Pirvu, Traian A},
  journal={Mathematics and Financial Economics},
  volume={19},
  number={2},
  pages={261--291},
  year={2025},
  publisher={Springer}
}

@article{HW2021,
  title={Merton’s portfolio problem under Volterra Heston model},
  author={Han, Bingyan and Wong, Hoi Ying},
  journal={Finance Research Letters},
  volume={39},
  pages={101580},
  year={2021},
  publisher={Elsevier}
}

@article{M1963,
  title={The variation of certain speculative prices},
  author={Mandelbrot, Benoit and others},
  journal={Journal of business},
  volume={36},
  number={4},
  pages={394},
  year={1963},
  publisher={Springer}
}

@article{R1994,
  title={Implied binomial trees},
  author={Rubinstein, Mark},
  journal={The journal of finance},
  volume={49},
  number={3},
  pages={771--818},
  year={1994},
  publisher={Wiley Online Library}
}

@book{G2004,
  title={Monte Carlo methods in financial engineering},
  author={Glasserman, Paul},
  volume={53},
  year={2004},
  publisher={Springer}
}
% ════════════════════════════════════════════════════
\appendix
\renewcommand{\thesection}{Appendix \Alph{section}}

\section{Exact solution of Kraft (2005) benchmark}
\label{app:affine}

As a closed-form benchmark we specialize the problem in two ways: the risk premium is taken
proportional to the variance, $\mu-r=\bar{\lambda} v$ with $\bar{\lambda}\in\mathbb{R}$, and
intermediate consumption is excluded, leaving a terminal-wealth-only objective. The wealth evolves as,
\begin{equation*}
  dx_t = x_t\bigl[(r+\bar{\lambda}\,\pi_t v_t)\,dt + \pi_t\sqrt{v_t}\,dW^S_t\bigr],
  \label{eq:kraft-wealth}
\end{equation*}
the variance dynamics given by~\cref{eq:var} are unchanged, and the investor controls only the portfolio weight $\pi$, solving
\begin{equation*}
  V(t,x,v)=\sup_{\pi\in\mathcal{A}}\;
  \mathbb{E}_{t,x,v}\!\left[e^{-\delta(T-t)}\frac{x_T^{1-\gamma}}{1-\gamma}\right].
  \label{eq:kraft-value}
\end{equation*}%
\footnote{Consumption is removed from the objective, so
$U(\cdot)=(\cdot)^{1-\gamma}/(1-\gamma)$ is evaluated only at the terminal wealth
$x_T>0$, never at zero. This is the terminal-wealth problem of \citet{K2005}, not
the $c\to0$ limit of \cref{eq:objective,eq:value}.}
The HJB equation is then \cref{eq:hjbG} with the consumption term removed (the
supremum taken over $\pi$ alone) and terminal condition in~\cref{eq:termG}. Its closed-form solution follows--

\begin{proposition}[]
\label{prop:kraft}
Suppose intermediate consumption is suppressed (terminal-wealth objective only)
and the risk premium is proportional to the variance,
\begin{equation}
  \mu - r = \bar{\lambda}\,v, \qquad \bar{\lambda} \in \mathbb{R},
  \label{eq:affine-premium}
\end{equation}
so that the market price of risk $(\mu-r)/\sqrt{v}=\bar{\lambda}\sqrt{v}$ is linear in
$\sqrt{v}$. Define
\begin{equation}
  \eta := \frac{\sigma^2}{2}\,\frac{\gamma+(1-\gamma)\rho^2}{\gamma},
  \qquad
  \beta := \frac{(1-\gamma)\sigma\rho\bar{\lambda}}{\gamma}-\kappa,
  \qquad
  \phi := \frac{(1-\gamma)\bar{\lambda}^2}{2\gamma},
  \label{eq:abc}
\end{equation}
and assume the discriminant condition $\Delta^2 := \beta^2 - 4\eta\phi \ge 0$.
Then the reduced HJB~\cref{eq:hjbG} with terminal condition in~\cref{eq:termG} admits the closed-form solution
\begin{equation}
  g(t,v) = A(t) + B(t)\,v,
  \qquad
  V(t,x,v) = \frac{x^{1-\gamma}}{1-\gamma}\,e^{A(t)+B(t)v},
  \label{eq:g-affine}
\end{equation}
where $B$ solves the scalar Riccati equation and $A$ is obtained by quadrature,
\begin{align}
  B'(t) &= -\bigl(\eta\,B(t)^2 + \beta\,B(t) + \phi\bigr), & B(T)&=0, \label{eq:riccati}\\
  A'(t) &= \delta - (1-\gamma)\,r - \kappa\theta\,B(t),       & A(T)&=0, \label{eq:Aode}
\end{align}
both available in closed-form. The optimal controls are
\begin{equation}
  \pi^{*}(t) = \frac{\bar{\lambda}}{\gamma} + \frac{\sigma\rho}{\gamma}\,B(t),
  \qquad
  u^{*}\equiv 0,
  \label{eq:pi-kraft}
\end{equation}
so the optimal portfolio weight is deterministic. When $\delta=0$ this coincides
with the explicit power-utility solution of \citet{K2005}.
\end{proposition}

% \begin{proof}
%     The proof is hidden to reduce compilation time. 
% \end{proof}

\begin{proof}
With consumption suppressed, the supremum in \cref{eq:hjbG} is over $\pi$ alone;
the first-order condition gives \cref{eq:pi-kraft} and, on substitution, the
reduced HJB becomes
\[
  0 = \frac{g_t-\delta}{1-\gamma} + r
      + \frac{\bigl[(\mu-r)+\sigma v\rho\,g_v\bigr]^2}{2\gamma v}
      + \frac{\kappa(\theta-v)}{1-\gamma}\,g_v
      + \frac{\sigma^2 v}{2(1-\gamma)}\bigl(g_{vv}+g_v^2\bigr).
\]
Insert \cref{eq:affine-premium}, multiply by $(1-\gamma)$, and substitute the
affine ansatz $g=A(t)+B(t)v$ (so $g_v=B$, $g_{vv}=0$). The bracketed term becomes
$v(\bar{\lambda}+\sigma\rho B)^2/(2\gamma)\cdot(1-\gamma)$, and collecting the coefficients
of $v^0$ and $v^1$ yields exactly~\cref{eq:Aode,eq:riccati} with the
constants given in~\cref{eq:abc}. The terminal condition $g(T,v)=0$ forces $A(T)=B(T)=0$.

Since $\gamma+(1-\gamma)\rho^2=\gamma(1-\rho^2)+\rho^2>0$ we have $\eta>0$, so under
$\Delta^2\ge0$ the quadratic $\eta B^2+\beta B+\phi$ has real roots
$R_{\pm}=(-\beta\pm\Delta)/(2\eta)$. Integrating \cref{eq:riccati} from its
terminal condition gives, with $\tau=T-t$,
\begin{equation*}
  B(t) = \frac{\phi}{\eta}\,
         \frac{e^{\Delta\tau}-1}{R_{+}\,e^{\Delta\tau}-R_{-}},
  \qquad
  A(t) = \bigl((1-\gamma)r-\delta\bigr)(T-t) + \kappa\theta\!\int_t^T\! B(s)\,ds,
  \label{eq:B-closed}
\end{equation*}
the latter integral being elementary. The ansatz solves the PDE identically, so by
the verification argument of \citet{K2005} the candidate \cref{eq:g-affine}
is the value function and \cref{eq:pi-kraft} the optimal control.
\end{proof}

% =====================================================================
%  Appendix B — Exact solution of the constant-drift special case
%  Companion to Appendix A.  Requires \usepackage{amsmath,amssymb}.
% =====================================================================

\section{Exact solution of Boguslavskaya--Muravey (2016) benchmark}
\label{app:bm}

In this case, intermediate consumption is excluded (terminal-wealth objective only), the
risk-free and discount rates are $r=0$ and $\delta=0$, and the risk premium is held constant, $\mu-r=\mu$, rather than proportional to the variance. The wealth dynamics in~\cref{eq:wealth}
reduce to $dx_t=\pi_t x_t\bigl(\mu\,dt+\sqrt{v_t}\,dW^S_t\bigr)$ with the variance process in~\cref{eq:cir}
unchanged, and the investor solves
\begin{equation}
V(t,x,v)=\sup_{\pi\in\mathcal{A}}\;\mathbb{E}_{t,x,v}\!\left[\frac{x_T^{\,1-\gamma}}{1-\gamma}\right].
\end{equation}
The reduced HJB is then \cref{eq:hjbG} with the consumption term removed (the supremum taken over $\pi$
alone) and terminal condition in \cref{eq:termG}. Because $\mu$ is constant, the affine ansatz of~\ref{app:affine} no longer solves the equation and the solution is expressed through Whittaker functions as follows.

\begin{proposition}[Constant-drift closed-form]\label{prop:bm}
Under the specialization above, define
\begin{equation}
\bar\delta \;=\; 1+\rho^2\,\frac{1-\gamma}{\gamma},\qquad
C \;=\; \frac{\gamma-1}{\gamma}\,\frac{\mu^2}{2}\,\bar\delta,\qquad
\text{\textnormal{\textlambda}} \;=\; -\frac{\kappa\theta}{\sigma^2}+\frac{(1-\bar\delta)\,\mu}{\rho\sigma},
\label{eq:bmconstants}
\end{equation}
and, assuming $\bigl(\text{\textnormal{\textlambda}}+\tfrac12\bigr)^2+\tfrac{2C}{\sigma^2}\ge 0$,
\begin{equation}
\text{\textnormal{\texteta}} \;=\; \sqrt{\Bigl(\text{\textnormal{\textlambda}}+\tfrac12\Bigr)^{2}+\frac{2C}{\sigma^2}},
\qquad
\Psi(v,t) \;=\; \frac{2\kappa v}{\sigma^2\bigl(e^{\kappa(T-t)}-1\bigr)} .
\label{eq:bmpsi}
\end{equation}
Then the reduced log-value function solving \cref{eq:hjbG,eq:termG} is
\begin{equation}
g(t,v) \;=\; \frac{1}{\bar\delta}\,\log f(v,t),\qquad
f(v,t) \;=\; \frac{\Gamma(\text{\textnormal{\texteta}}-\text{\textnormal{\textlambda}}+\tfrac12)}{\Gamma(2\text{\textnormal{\texteta}}+1)}\,
e^{-\Psi(v,t)/2}\,\Psi(v,t)^{\text{\textnormal{\textlambda}}}\,M_{\text{\textnormal{\textlambda}},\text{\textnormal{\texteta}}}\!\bigl(\Psi(v,t)\bigr),
\label{eq:bmg}
\end{equation}
where $M_{\text{\textnormal{\textlambda}},\text{\textnormal{\texteta}}}$ is the Whittaker function and $\Gamma$ the Gamma function, with value function
$V(t,x,v)=\tfrac{x^{1-\gamma}}{1-\gamma}\,e^{g(t,v)}$. The optimal portfolio weight is
\begin{equation}
\pi^*(t,v) \;=\; \frac{\mu}{\gamma v}+\frac{\sigma\rho}{\gamma}\,g_v(t,v),
\qquad
g_v(t,v) \;=\; \frac{1}{\bar\delta}\,\frac{\text{\textnormal{\texteta}}+\text{\textnormal{\textlambda}}+\tfrac12}{v}\,
\frac{M_{1+\text{\textnormal{\textlambda}},\text{\textnormal{\texteta}}}\!\bigl(\Psi\bigr)}{M_{\text{\textnormal{\textlambda}},\text{\textnormal{\texteta}}}\!\bigl(\Psi\bigr)},
\label{eq:bmpi}
\end{equation}
and $u^*\equiv 0$.
\end{proposition}

\begin{proof}
    The derivation is given in \citet{BM2016}. We restate the result here in the notation of this paper and use it only as a benchmark, so we do not reproduce the proof.
\end{proof}

% ════════════════════════════════════════════════════
\section{Training configurations}
\label{app:training}

All experiments in Sections~\ref{sec:kraft_bench}--\ref{sec:general_numerical} share the same optimizer and learning schedule. We use the Adam
optimizer with the learning rate annealed to $10^{-5}$ on a cosine schedule over
$50{,}000$ epochs, and gradients clipped at $1.0$. Only the initial learning 
rate and the residual and terminal loss weights $(\lambda_{r},\lambda_{T})$ differ 
across the experiments, and are listed in Table~\ref{tab:training_settings}. 
All reported errors in Tables~\ref{tab:kraft_errors}--\ref{tab:bm_errors} are 
averaged over ten training runs with random seeds $42$--$51$. The approximation results illustrated in Figures~\ref{fig:Kraft_MLP_bench}--\ref{fig:BM_FLM_bench} in the benchmark problems are from a single training run for each NN, 
using an MLP of size $(15,15,10)$ and an FLM of size $64$ for the Kraft benchmark and an MLP of size $(10,10,10)$ and an FLM of size $36$ for the Boguslavskaya--Muravey benchmark. For the general problem, a single training run of an MLP of size $(10,10,10)$ and an FLM of size $36$ is used throughout Section~\ref{sec:general_numerical}, for both the figures and the Monte Carlo consistency check.

\begin{table}[htbp]
\centering
\renewcommand{\arraystretch}{1}
\setlength{\tabcolsep}{12pt}
\begin{tabular}{llcc}
\toprule
Experiment section & NN model & $(\lambda_{r},\lambda_{T})$ & Initial LR \\
\midrule
Kraft Benchmark                  & MLP & $(1,2)$  & $10^{-3}$ \\
                       & FLM & $(10,1)$ & $10^{-3}$ \\
\midrule
Boguslavskaya--Muravey Benchmark & MLP & $(1,2)$  & $10^{-3}$ \\
                       & FLM & $(15,1)$ & $10^{-4}$ \\
\midrule
General Problem                & MLP & $(1,2)$  & $10^{-3}$ \\
                       & FLM & $(15,1)$ & $10^{-4}$ \\
\bottomrule
\end{tabular}
\caption{Loss weights and initial learning rate for each experiment. All other
optimizer and schedule settings are shared and stated in the text above.}
\label{tab:training_settings}
\end{table}

The general problem is trained on the loss function in~\cref{eq:loss} with the
residual in~\cref{eq:residual} and coefficients in~\cref{eq:coeffs}. Both benchmarks
remove consumption, so the term $\gamma\,e^{-\widehat{g}/\gamma}$ vanishes and the
residual becomes
\begin{equation}
  \mathcal{R}_{\mathrm{b}}(t,v;\Theta) = \widehat{g}_t + a(v)\,\widehat{g}_{vv}
  + b(v)\,\widehat{g}_v + q(v)\,\widehat{g}_v^{\,2} - c_0(v).
  \label{eq:residual_bench}
\end{equation}
The coefficients $a(v)$ and $q(v)$ are unchanged from~\cref{eq:coeffs}, while
$b(v)$ and $c_0(v)$ specialize to each benchmark's risk premium. For the Kraft
benchmark $\mu-r=\bar{\lambda}v$,
\begin{equation}
  b(v) = \kappa(\theta-v) + \frac{(1-\gamma)\sigma\rho\bar{\lambda}v}{\gamma},
  \qquad
  c_0(v) = \delta - (1-\gamma)r - \frac{(1-\gamma)\bar{\lambda}^2 v}{2\gamma}.
  \label{eq:kraft_coeffs}
\end{equation}
For the Boguslavskaya--Muravey benchmark $\mu-r=\mu$ with $r=\delta=0$,
\begin{equation}
  b(v) = \kappa(\theta-v) + \frac{(1-\gamma)\sigma\rho\mu}{\gamma},
  \qquad
  c_0(v) = -\frac{(1-\gamma)\mu^2}{2\gamma v}.
  \label{eq:bm_coeffs}
\end{equation}
Both benchmarks use the loss in~\cref{eq:loss}, with $\mathcal{R}$ replaced by
$\mathcal{R}_{\mathrm{b}}$, which has the coefficients given by~\cref{eq:kraft_coeffs} for Kraft and~\cref{eq:bm_coeffs} for Boguslavskaya--Muravey.

% ════════════════════════════════════════════════════
\section{Parameter sensitivity of the general problem}
\label{app:sensitivity}
 
The results in Section~\ref{sec:general_numerical} use a single model parameter set. To
test whether the method is robust to changes in the model parameters, we solve the general problem for
four further sets and do the same Monte Carlo self-consistency check with the identical setup in
Section~\ref{sec:general_numerical}. Varying the mean-reversion speed $\kappa$ and the drift $\mu$ around their baseline values, we take $\kappa\in\{4,10\}$ and
$\mu\in\{0.06,0.10\}$. All other parameters are held fixed, and each set is solved at both $\gamma = 0.5$ and $\gamma = 2$.
 
The drift $\mu$ does not enter the variance process, so the training domain is
unchanged when only $\mu$ varies. The speed $\kappa$ enters the CIR dynamics, so
$v_{\max}$ is recomputed from the quantile bound of
Section~\ref{subsec:training_loss} for each $\kappa$. This gives
$v_{\max}=0.209$ for $\kappa=4$ and $v_{\max}=0.18$ for $\kappa=10$. The floor
$v_{\min}=0.005$ is fixed throughout. Table~\ref{tab:sens_summary} lists the five sets of model parameters. The Monte Carlo consistency results for each $v_0$ for the baseline parameters are reported in Table~\ref{tab:general_mc}. Table~\ref{tab:mc_summary} reports the mean and maximum absolute relative error $|\varepsilon_{\mathrm{rel}}|=|V^{\mathrm{NN}}-V^{\mathrm{MC}}|/|V^{\mathrm{MC}}|$ over $v_0\in[0.01,0.16]$, for each network and parameter set. $V^{\mathrm{NN}}$ stays very close to $V^{\mathrm{MC}}$ with a maximum relative error $\le 0.63\%$ across all experiments, therefore both NNs remain self-consistent for all of the tested parameter sets.
 
\begin{table}[htbp]
\centering
\renewcommand{\arraystretch}{1}
\setlength{\tabcolsep}{8pt}
\begin{tabular}{lcccc}
\toprule
Set & $\kappa$ & $\mu$ & $v_{\max}$ & Clamp\\
\midrule
Baseline & 5  & 0.08 & 0.200 & $0.20\%$ \\
1        & 4  & 0.06 & 0.209 & $0.56\%$ \\
2        & 4  & 0.10 & 0.209 & $0.56\%$ \\
3        & 10 & 0.06 & 0.180 & $0.01\%$ \\
4        & 10 & 0.10 & 0.180 & $0.01\%$ \\
\bottomrule
\end{tabular}
\caption{Parameter variations around the baseline. Clamp is the maximum
fraction of path-time on which the control input is held at the nearest domain
boundary.}
\label{tab:sens_summary}
\end{table}

\begin{table}[htbp]
\centering
\renewcommand{\arraystretch}{1}
\setlength{\tabcolsep}{8pt}
\begin{tabular}{c|ccc|ccc}
\toprule
$v_0$ & $V^{\mathrm{NN}}_{\mathrm{MLP}}$ & $V^{\mathrm{MC}}_{\mathrm{MLP}}\pm \text{CI}_{95\%}$ & $|\varepsilon_{\mathrm{rel}}|_{\mathrm{MLP}}$ (\%) & $V^{\mathrm{NN}}_{\mathrm{FLM}}$ & $V^{\mathrm{MC}}_{\mathrm{FLM}}\pm \text{CI}_{95\%}$ & $|\varepsilon_{\mathrm{rel}}|_{\mathrm{FLM}}$ (\%) \\
\midrule
0.01 & 3.726 & $3.732 \pm 0.009$ & 0.17 & 3.726 & $3.732 \pm 0.009$ & 0.17 \\
0.02 & 3.695 & $3.697 \pm 0.006$ & 0.06 & 3.693 & $3.697 \pm 0.006$ & 0.11 \\
0.03 & 3.677 & $3.684 \pm 0.006$ & 0.17 & 3.675 & $3.684 \pm 0.006$ & 0.23 \\
0.04 & 3.665 & $3.663 \pm 0.007$ & 0.06 & 3.664 & $3.663 \pm 0.007$ & 0.03 \\
0.05 & 3.655 & $3.656 \pm 0.007$ & 0.03 & 3.655 & $3.656 \pm 0.007$ & 0.05 \\
0.06 & 3.648 & $3.648 \pm 0.005$ & 0.02 & 3.647 & $3.648 \pm 0.005$ & 0.05 \\
0.07 & 3.641 & $3.636 \pm 0.005$ & 0.13 & 3.640 & $3.636 \pm 0.005$ & 0.09 \\
0.08 & 3.635 & $3.636 \pm 0.005$ & 0.01 & 3.634 & $3.636 \pm 0.005$ & 0.04 \\
0.09 & 3.630 & $3.628 \pm 0.005$ & 0.05 & 3.630 & $3.628 \pm 0.005$ & 0.05 \\
0.10 & 3.626 & $3.621 \pm 0.006$ & 0.13 & 3.626 & $3.621 \pm 0.006$ & 0.15 \\
0.11 & 3.622 & $3.620 \pm 0.005$ & 0.05 & 3.622 & $3.620 \pm 0.005$ & 0.08 \\
0.12 & 3.618 & $3.624 \pm 0.005$ & 0.17 & 3.619 & $3.624 \pm 0.005$ & 0.15 \\
0.13 & 3.615 & $3.619 \pm 0.005$ & 0.11 & 3.615 & $3.619 \pm 0.005$ & 0.11 \\
0.14 & 3.612 & $3.615 \pm 0.005$ & 0.09 & 3.612 & $3.615 \pm 0.005$ & 0.09 \\
0.15 & 3.609 & $3.610 \pm 0.006$ & 0.01 & 3.609 & $3.610 \pm 0.006$ & 0.02 \\
0.16 & 3.607 & $3.606 \pm 0.005$ & 0.01 & 3.607 & $3.606 \pm 0.005$ & 0.01 \\
\bottomrule
\end{tabular}
\caption{Monte Carlo self-consistency check, baseline parameters
($\kappa=5$, $\mu=0.08$): for each NN, the reported value
$V^{\mathrm{NN}}$ against the simulated value $V^{\mathrm{MC}}$ and its $95\%$
confidence interval half-width, under that NN's own controls, at $x_0=1$
over $v_0\in[0.01,0.16]$. The two $V^{\mathrm{MC}}$ columns nearly coincide because
the approximated controls are very close. The columns $|\varepsilon_{\mathrm{rel}}|$ report the
absolute relative error $|V^{\mathrm{NN}}-V^{\mathrm{MC}}|/|V^{\mathrm{MC}}|$ in percent.}
\label{tab:general_mc}
\end{table}

\begin{table}[htbp]
\centering
\renewcommand{\arraystretch}{1}
\setlength{\tabcolsep}{14pt}
\begin{tabular}{clcc cc cc}
\toprule
 & & & & \multicolumn{2}{c}{MLP $|\varepsilon_{\mathrm{rel}}|$ (\%)} & \multicolumn{2}{c}{FLM $|\varepsilon_{\mathrm{rel}}|$ (\%)} \\
\cmidrule(lr){5-6}\cmidrule(lr){7-8}
$\gamma$ & Set & $\kappa$ & $\mu$ & mean & max & mean & max \\
\midrule
\multirow{5}{*}{$0.5$}
 & Baseline & 5  & 0.08 & 0.08 & 0.17 & 0.09 & 0.23 \\
 & 1        & 4  & 0.06 & 0.05 & 0.11 & 0.05 & 0.13 \\
 & 2        & 4  & 0.10 & 0.18 & 0.38 & 0.23 & 0.63 \\
 & 3        & 10 & 0.06 & 0.04 & 0.08 & 0.03 & 0.08 \\
 & 4        & 10 & 0.10 & 0.09 & 0.21 & 0.11 & 0.25 \\
\midrule
\multirow{5}{*}{$2$}
 & Baseline & 5  & 0.08 & 0.09 & 0.11 & 0.06 & 0.12 \\
 & 1        & 4  & 0.06 & 0.04 & 0.07 & 0.06 & 0.12 \\
 & 2        & 4  & 0.10 & 0.05 & 0.09 & 0.11 & 0.18 \\
 & 3        & 10 & 0.06 & 0.09 & 0.11 & 0.06 & 0.15 \\
 & 4        & 10 & 0.10 & 0.03 & 0.07 & 0.07 & 0.15 \\
\bottomrule
\end{tabular}
\caption{Monte Carlo self-consistency across parameter sets for two risk-aversion levels ($\gamma=0.5$ and $\gamma=2$).}
\label{tab:mc_summary}
\end{table}

\section{Finite-difference reference for the general problem}
\label{app:fd}
We solve the reduced HJB of the general problem with a Crank--Nicolson FD method for the baseline parameter case with $\gamma=0.5$.
The FD solution is itself an approximation, and since no boundary condition is available, it needs a numerical treatment at both ends of its domain. 
We use the domain $v\in[0.0005,\,1]$, from one tenth of $v_{\min}$ to five times $v_{\max}$, so that the boundary treatment does not affect the solution on $\mathcal{D}$. In the interior of the domain, derivatives are approximated by central differences. At both ends, the diffusion term $a(v)\,g_{vv}$ is set to zero and $g_v$ is approximated by a one-sided difference. We use a uniform grid with $\Delta v=1.25\times10^{-4}$ and $4000$ time steps. Refining the grid, halving the lower end, or doubling the upper end of the variance domain changes the FD solution on $\mathcal{D}$ by less than $2\times10^{-5}$.
Table~\ref{tab:general_fd} reports the mean differences between each NN and the FD solution.

\vspace{1em}
\begin{table}[htbp]
\centering
\renewcommand{\arraystretch}{1.5}
\setlength{\tabcolsep}{3.75pt}
\begin{tabular}{ccccccc}
\hline
Model
  & $\langle(\widehat{g}-g_{_\mathrm{FD}})^{2}\rangle$
  & $\langle|\widehat{g}-g_{_\mathrm{FD}}|\rangle$
  & $\langle(\widehat{\pi}^{*}-\pi^{*}_{_\mathrm{FD}})^{2}\rangle$
  & $\left\langle{|\widehat{\pi}^{*}-\pi^{*}_{_\mathrm{FD}}|}/{\pi^{*}_{_\mathrm{FD}}}\right\rangle$
  & $\langle(\widehat{u}^{*}-u^{*}_{_\mathrm{FD}})^{2}\rangle$
  & $\left\langle{|\widehat{u}^{*}-u^{*}_{_\mathrm{FD}}|}/{u^{*}_{_\mathrm{FD}}}\right\rangle$\\
\hline
MLP & $1.69 \times 10^{-6}$ & $1.11 \times 10^{-3}$ & $8.44 \times 10^{-4}$ & $0.42\%$ & $3.09 \times 10^{-6}$ & $0.22\%$\\
FLM & $2.94 \times 10^{-7}$ & $4.28 \times 10^{-4}$ & $1.65 \times 10^{-3}$ & $0.59\%$ & $2.87 \times 10^{-7}$ & $0.09\%$\\
\hline
\end{tabular}
\caption{Mean differences between the NN approximations and the FD reference solution for the general problem with baseline parameters and $\gamma=0.5$. $\langle\cdot\rangle$ denotes the average over the test grid in $\mathcal{D}$.}
\label{tab:general_fd}
\end{table}

\end{document}